\documentclass[11pt,a4paper]{article}
\usepackage[a4paper,margin=1.00in]{geometry}
\usepackage[T1]{fontenc}
\usepackage{lmodern}
\usepackage{amsmath,amssymb,amsthm,mathtools,mathrsfs}
\usepackage{enumitem}
\usepackage{microtype}
\usepackage{hyperref}
\usepackage{tikz-cd}

\allowdisplaybreaks[4]
\numberwithin{equation}{section}
\newtheorem{theorem}{Theorem}[section]
\newtheorem{lemma}[theorem]{Lemma}
\newtheorem{proposition}[theorem]{Proposition}
\newtheorem{corollary}[theorem]{Corollary}
\newtheorem{example}[theorem]{Example}
\theoremstyle{definition}
\newtheorem{definition}[theorem]{Definition}
\newtheorem{remark}[theorem]{Remark}

\title{Entropy numbers of compact embeddings between generalized Besov--Morrey spaces on bounded domains}
\author{Zhen Liu}
\date{\today}
\begin{document}
\maketitle
\begin{abstract}
We investigate the entropy numbers of compact embeddings between generalized Besov--Morrey spaces on bounded domains.
Based on wavelet decompositions, we first study the entropy numbers of embeddings between finite-dimensional generalized Morrey sequence spaces. 
This leads to general upper and lower estimates for the corresponding function space embeddings.
Under additional assumptions on the Morrey functions, we obtain sharp estimates for entropy numbers in several parameter ranges.
We also discuss consequences for related generalized Morrey smoothness spaces and an application to the Dirichlet problem.
\end{abstract}


\medskip
\noindent\textbf{2020 (MSC): }
46E35, 47B06, 41A46.

%======================================================
\section{Introduction}\label{sec:intro}
%======================================================

Generalized Morrey spaces, which go back to Mizuhara \cite{Miz91} and Nakai \cite{Nakai94}, provide a natural extension of the classical Morrey spaces.
Roughly speaking, the power function $t^{d/u}$ appearing in the definition of the classical Morrey spaces is replaced by a more general function $\varphi$.
This allows us to describe local behavior that cannot necessarily be expressed in terms of a single power function; see also \cite{HMS24}.
For recent results on embeddings between generalized Morrey spaces and their weighted counterparts, we refer to \cite{Liu26}.
For applications of generalized Morrey spaces and their weighted variants to partial differential equations, we refer, for example, to \cite{GS13,GS15,DHS17,BS20,S24,CZ26,NSSS26}.

The classical Besov--Morrey spaces $\mathcal N^s_{u,p,q}(\mathbb R^d)$ were introduced by Kozono and Yamazaki \cite{KY94} in their study of semilinear heat equations and the Navier--Stokes equation.
For further developments concerning Morrey smoothness spaces in connection with nonlinear partial differential equations, we refer to \cite{Maz03,Z23,BKS24}. 
Based on generalized Morrey spaces, Nakamura, Noi and Sawano \cite{NNS16} introduced their generalized counterparts
$\mathcal N^s_{\varphi,p,q}(\mathbb R^d)$.
Wavelet decompositions and embeddings of these spaces were investigated in \cite{HMS22,HLMS25}.
We also mention the related scales of Triebel--Lizorkin--Morrey spaces and their generalized counterparts \cite{TX05,NNS16}, as well as generalized Besov-type and Triebel--Lizorkin-type
spaces \cite{HL23}.

In the classical Morrey setting, continuous and compact embeddings between Besov--Morrey spaces on bounded domains were studied by Haroske and Skrzypczak \cite{HS13}.
The authors subsequently investigated the entropy numbers of compact embeddings between Besov--Morrey and Triebel--Lizorkin--Morrey spaces in \cite{HS20}.
Recently, Haroske, Moura and Skrzypczak \cite{HMS26} established necessary and sufficient conditions for continuous and compact embeddings between generalized Morrey smoothness spaces on bounded domains.
These results provide the starting point for the present paper.

Let $\Omega$ be a bounded $C^\infty$ domain in $\mathbb R^d$.
Our main purpose is to investigate the entropy numbers of the compact embedding
\begin{equation}\label{eq:main-embedding}
\operatorname{id}_{\mathcal N}:
\mathcal N^{s_1}_{\varphi_1,p_1,q_1}(\Omega)
\hookrightarrow
\mathcal N^{s_2}_{\varphi_2,p_2,q_2}(\Omega),
\end{equation}
where $s_i\in\mathbb R$, $0<p_i<\infty$, $0<q_i\le\infty$ and $\varphi_i\in\mathcal G_{p_i}$, $i=1,2$.
The compactness of this embedding was characterized in \cite[Theorem~4.1]{HMS26}.
Here $\mathcal G_p$ denotes the class of all positive non-decreasing functions $\varphi$ on $(0,\infty)$ such that $t^{-d/p}\varphi(t)$ is non-increasing; see Definition~\ref{def:Gp}.

Based on the wavelet characterization of generalized Besov--Morrey spaces established in \cite{HMS22}, we reduce the investigation of \eqref{eq:main-embedding} to that of the corresponding sequence space embedding on a cube.
The main difficulty is then to estimate the entropy numbers of embeddings between finite-dimensional generalized Morrey sequence spaces, which were recently introduced and studied in \cite{HS25}.
Unlike in the classical case, the Morrey functions need not be equivalent to power functions near the origin.
The interplay between the behavior of these functions and the smoothness parameters is thus essential in determining the asymptotic behavior of the entropy numbers.

Our first main result, Theorem~\ref{thm:global}, provides general upper and lower estimates for the entropy numbers of \eqref{eq:main-embedding} without any additional assumptions on the Morrey functions beyond those required for compactness.
In particular, we have
\[
e_k(\operatorname{id}_{\mathcal N})
\gtrsim k^{-(s_1-s_2)/d},
\qquad k\in\mathbb N.
\]
Moreover, if $s_1>s_2$, $p_1\ge p_2$ and
\[
\sup_{0<t\le1}
\frac{\varphi_2(t)}{\varphi_1(t)}<\infty,
\]
then the embedding is compact and
\[
e_k(\operatorname{id}_{\mathcal N})
\sim k^{-(s_1-s_2)/d},
\qquad k\in\mathbb N;
\]
see Corollary~\ref{cor:range}.
However, as illustrated by the examples in Section~\ref{sec:general}, compactness alone does not guarantee this asymptotic behavior, even when $p_1=p_2$.

We next consider the case $p_1<p_2$ under the additional assumption
\[
\sup_{0<t\le1}
\frac{\varphi_2(t)}
{\varphi_1(t)^{p_1/p_2}}<\infty.
\]
If $s_1-s_2>d(1/p_1-1/p_2)$, then the embedding is compact and for the entropy numbers we again obtain $e_k(\operatorname{id}_{\mathcal N})\sim k^{-(s_1-s_2)/d}$, $k\in\mathbb N$; see Theorem~\ref{thm:large-smoothness}.
In the remaining cases, however, the behavior of the entropy numbers may be different.

To describe this phenomenon, we introduce in Section~\ref{sec:sparse} a growth index $\kappa_\varphi$ for $\varphi\in\mathcal G_p$, which controls the ratios of $\varphi$ at different scales near the origin and is invariant under equivalent choices of $\varphi$ on $(0,1]$.
In the limiting case $s_1-s_2=d(1/p_1-1/p_2)$, under the assumption $\kappa_{\varphi_1}<d/p_1$, the embedding is compact and we obtain upper and lower estimates for the entropy numbers which differ only by a logarithmic factor; see Theorem~\ref{thm:endpoint}.

If $0<s_1-s_2<d(1/p_1-1/p_2)$, assuming again $\kappa_{\varphi_1}<d/p_1$ and the compactness of \eqref{eq:main-embedding}, we obtain for the entropy numbers
\[
e_{\lceil V_J\rceil}(\operatorname{id}_{\mathcal N})
\sim
\left\|\left(2^{-j(s_1-s_2)}
\varphi_1(2^{-j})^{p_1/p_2-1}\right)_{j\ge J}\right\|_{\ell_{q_*}}
\]
for every sufficiently large $J$, where
\[
V_J=2^{Jd}\varphi_1(2^{-J})^{p_1}
\left(1+\log\frac1{\varphi_1(2^{-J})}\right),
\qquad \frac1{q_*}=\left(\frac1{q_2}-\frac1{q_1}\right)_+;
\]
see Theorem~\ref{thm:sparse-window}.
Moreover, let $\varphi_1(t)=\varphi_2(t)=t^{d/u}$, $t>0$, with $0<p_1<p_2\le u<\infty$, and assume that
\[
\frac{dp_1}{u}
\left(\frac1{p_1}-\frac1{p_2}\right)
<s_1-s_2<
d\left(\frac1{p_1}-\frac1{p_2}\right).
\]
Then the embedding is compact and the entropy numbers satisfy
\[
e_k\left(
\operatorname{id}_{\mathcal N}:
\mathcal N^{s_1}_{u,p_1,q_1}(\Omega)
\hookrightarrow
\mathcal N^{s_2}_{u,p_2,q_2}(\Omega)
\right)
\sim k^{-\alpha}(\log(e+k))^\alpha,
\qquad k\in\mathbb N,
\]
where
\[
\alpha=
\frac{u}{u-p_1}
\left(
\frac{s_1-s_2}{d}
-\frac{p_1}{u}
\left(\frac1{p_1}-\frac1{p_2}\right)
\right).
\]
Thus we characterize the asymptotic behavior of the entropy numbers in the above parameter range, improving the result of \cite[Theorem~4.4(ii)]{HS20}; see Corollary~\ref{cor:log-exception} and Remark~\ref{rem:HS20-comp}.
The same equivalence also holds for the Triebel--Lizorkin--Morrey spaces; see Corollary~\ref{cor:E-entropy}.

The paper is organized as follows.
In Section~\ref{sec:pre}, we recall the definitions and basic properties of generalized Morrey smoothness spaces and entropy numbers.
In Section~\ref{sec:general}, we first study the entropy numbers of embeddings between finite-dimensional generalized Morrey sequence spaces and then establish general upper and lower estimates for the entropy numbers of the corresponding function space embeddings.
Section~\ref{sec:sparse} is devoted to the case $p_1<p_2$, where we distinguish three cases according to the relation between $s_1-s_2$ and $d(1/p_1-1/p_2)$.
Finally, in Section~\ref{sec:applications}, we discuss the corresponding results for related generalized Morrey smoothness spaces and an application to the Dirichlet problem for the Poisson equation.

%======================================================
\section{Preliminaries}\label{sec:pre}
%======================================================

We first fix some notation. Let $\mathbb N=\{1,2,\ldots\}$ and $\mathbb N_0=\mathbb N\cup\{0\}$.
For $d\in\mathbb N$, let $\mathbb R^d$ denote the $d$-dimensional Euclidean space and $\mathbb Z^d$ the integer lattice.
For $a\in\mathbb R$, put $a_+:=\max\{a,0\}$. We denote by $\lfloor a\rfloor$ the largest integer not exceeding $a$ and by $\lceil a\rceil$ the smallest integer not less than $a$.

For $x\in\mathbb R^d$ and $r>0$, let $Q(x,r)$ be the closed cube centered at $x$ with side length $r$ and sides parallel to the coordinate axes. We write $Q(r):=Q(0,r)$. For any cube $Q$, denote by $\ell(Q)$ its side length and by $|Q|$ its Lebesgue measure.
Let $\mathcal Q$ be the collection of all dyadic cubes, namely, $\mathcal Q= \{Q_{j,k}:=2^{-j}([0,1)^d+k): j\in\mathbb Z, k\in\mathbb Z^d\}$.
For $P\in\mathcal Q$, put $j_P:=-\log_2 \ell(P)$.

The symbol $C$ denotes a positive constant whose value may change from line to line.
We write $A\lesssim B$ (or $B\gtrsim A$) if $A\le CB$ for a constant $C>0$ independent of the relevant variables, and $A\sim B$ if $A\lesssim B$ and $B\lesssim A$.
Given two (quasi-)Banach spaces $X$ and $Y$, we write $X \hookrightarrow Y$ to indicate that $X \subset Y$ and that the natural embedding is continuous.
We denote by $B_X$ the closed unit ball of a (quasi-)Banach space $X$.

%======================================================
\subsection{Generalized Morrey smoothness spaces}\label{ssec:gen-mor}
%======================================================

We first recall the definition and some basic properties of generalized Morrey spaces.

\begin{definition}\label{def:gen-mor}
    Let $0<p<\infty$ and $\varphi:(0,\infty)\to (0,\infty)$ be a function.
    The generalized Morrey space $\mathcal M_{\varphi,p}(\mathbb R^d)$ is defined as the set of all $f\in L_p^{\mathrm {loc}}(\mathbb R^d)$ such that
    \begin{equation}\label{eq:gen-mor}
        \|f\|_{\mathcal M_{\varphi,p}(\mathbb R^d)}
        :=\sup_{x\in\mathbb R^d,\,r>0}\varphi(r)
        \left(\frac1{|Q(x,r)|}\int_{Q(x,r)}|f(y)|^p\,dy\right)^{1/p}<\infty.
\end{equation}
\end{definition}

\begin{remark}\label{rem:gen-mor}
    If $\varphi(t)=t^{d/u}$ for $t>0$ and $0<p\le u<\infty$, then $\mathcal M_{\varphi,p}(\mathbb R^d)$ coincides with the classical Morrey space $\mathcal M_{u,p}(\mathbb R^d)$. 
    If $u=p$, the space coincides with the Lebesgue space $L_p(\mathbb R^d)$. 
    Moreover, for $\varphi\equiv 1$ we obtain $\mathcal M_{\varphi,p}(\mathbb R^d)=L_\infty(\mathbb R^d)$ by Lebesgue's differentiation theorem.
    We refer the reader to \cite[Chapter~12]{SDH20} for equivalent (quasi-)norms, examples, further properties and historical remarks on generalized Morrey spaces.
\end{remark}

We shall use the following standard class of Morrey functions $\varphi$.

\begin{definition}\label{def:Gp}
    Let $0<p<\infty$. The class $\mathcal G_p$ is the set of all non-decreasing functions $\varphi:(0,\infty)\to (0,\infty)$ such that $t^{-d/p}\varphi(t)$ is non-increasing. That is,
    \begin{equation}\label{eq:Gp}
        1\le\frac{\varphi(R)}{\varphi(r)}\le
        \left(\frac Rr\right)^{d/p},
        \qquad 0<r\le R<\infty.
    \end{equation}
\end{definition}

\begin{remark}\label{rem:Gp}
    The above definition can be traced back to \cite[p.~446]{Nakai00}.
    The use of $\mathcal G_p$ is natural in the theory of generalized Morrey spaces; see, for example, \cite[Proposition 22]{SDH20}.
    We assume
    \[
    \varphi(1)=1
    \]
    for every Morrey function considered throughout the paper.
    This causes no loss of generality, since a positive constant multiple of $\varphi$ only changes the quasi-norm by that constant.
    It follows from \eqref{eq:Gp} that $\mathcal G_{p_2} \subset \mathcal G_{p_1}$ for $0<p_1\le p_2<\infty$.

    By \eqref{eq:Gp}, $\varphi$ is doubling, that is, $\varphi(t)\le\varphi(2t)\le 2^{d/p}\varphi(t)$ for $t>0$. 
    Covering an arbitrary cube by a bounded number of dyadic cubes of comparable side length shows that the supremum in \eqref{eq:gen-mor} may be restricted to $\mathcal Q$, yielding an equivalent quasi-norm; see, for example, \cite[Remark~2.3]{HLMS25}.
    For more details about the class $\mathcal G_p$, we refer to \cite[Section~12.1.2]{SDH20}.
\end{remark}

We give some examples, partly taken from \cite[Example~10]{SDH20}; cf.\ also \cite[Examples~2.4]{HMS26}.

\begin{example}\label{ex:admissible}
Let $0<p<\infty$.
    \begin{enumerate}
        \item[\textnormal{(i)}] Let $u\in\mathbb R$ and $\varphi(t)=t^u$ for $t>0$. Then $\varphi$ belongs to $\mathcal G_p$ if and only if $0\le u \le \frac dp$.

        \item [\textnormal{(ii)}] Let $0<p\le u<\infty$. Then
        \begin{equation}\label{eq:phi-log-example}
            \varphi(t)=\begin{cases}
                t^{d/u}(1+\log(1/t))^b, \quad &0<t\le 1,\\
                t^{d/u}, \quad& t>1,
            \end{cases}
        \end{equation}
        for $0\le b\le d/u$, belongs to the class $\mathcal G_p$. Indeed, the derivative of $\log \varphi(t)$ with respect to $\log t$ on $(0,1)$ is $d/u-b/(1+\log(1/t))$, which belongs to $[0,d/p]$.
    \end{enumerate}
\end{example}

Let $\mathcal S(\mathbb R^d)$ be the Schwartz space and $\mathcal S'(\mathbb R^d)$ the space of tempered distributions.
Denote by $\mathcal F$ and by $\mathcal F^{-1}$ the Fourier transform and its inverse, respectively.
We now recall the generalized Morrey smoothness spaces introduced in \cite{NNS16,HL23}, following the normalization in \cite[Definition~2.5]{HLMS25}.

\begin{definition}\label{def:MA}
    Let $0<p<\infty$, $0<q\le \infty$, $s\in\mathbb R$, and $\varphi\in \mathcal G_p$.
    Let $\eta_0,\eta\in\mathcal S(\mathbb R^d)$ be nonnegative compactly supported functions satisfying
    \[
    \begin{gathered}
        \eta_0(x)>0\qquad\text{if }x\in Q(2),\\
        0\notin\operatorname{supp}\eta,\quad
        \eta(x)>0\qquad\text{if }x\in Q(2)\setminus Q(1).
    \end{gathered}
    \]
    For $j\in \mathbb N$, let $\eta_j(x):=\eta(2^{-j}x)$, $x\in \mathbb R^d$.

    \begin{enumerate}
        \item[\textnormal{(i)}] The generalized Besov--Morrey space $\mathcal N_{\varphi,p,q}^s(\mathbb R^d)$ is defined as the set of all $f\in\mathcal S'(\mathbb R^d)$ such that
        \[
        \|f\|_{\mathcal N_{\varphi,p,q}^s(\mathbb R^d)}
        :=\left(\sum_{j=0}^\infty 2^{j s q}
        \left\| \mathcal F^{-1}(\eta_j \mathcal Ff)
        \right\|_{\mathcal M_{\varphi,p}(\mathbb R^d)}^q\right)^{1/q}<\infty,
        \]
        with the usual modification if $q=\infty$.

        \item[\textnormal{(ii)}] If $q<\infty$, assume in addition that there exist $C,\varepsilon>0$ such that
        \begin{equation}\label{eq:int-con}
        \frac{t^\varepsilon}{\varphi(t)}\le C\frac{\tau^\varepsilon}{\varphi(\tau)},
        \qquad 0<\tau \le t <\infty.
        \end{equation}
        The generalized Triebel--Lizorkin--Morrey space $\mathcal E_{\varphi,p,q}^s(\mathbb R^d)$ is defined as the set of all $f\in\mathcal S'(\mathbb R^d)$ such that
        \[
        \|f\|_{\mathcal E_{\varphi,p,q}^s(\mathbb R^d)}
        := \left\|\left( \sum_{j=0}^{\infty} 2^{j s q}
        |\mathcal F^{-1}(\eta_j\mathcal Ff)(\cdot)|^q \right)^{1/q}
        \right\|_{\mathcal M_{\varphi,p}(\mathbb R^d)} < \infty,
        \]
        with the usual modification if $q=\infty$.

        \item[\textnormal{(iii)}] The generalized Besov-type space $B^{s,\varphi}_{p,q}(\mathbb R^d)$ is defined as the set of all $f\in\mathcal S'(\mathbb R^d)$ such that
        \[
        \|f\|_{B^{s,\varphi}_{p,q}(\mathbb R^d)}
        :=\sup_{P\in\mathcal Q}
        \frac{\varphi(\ell(P))}{|P|^{1/p}}
        \left[\sum_{j=\max\{j_P,0\}}^\infty 2^{jsq}
        \left(\int_P|\mathcal F^{-1}(\eta_j\mathcal Ff)(x)|^p\,dx\right)^{q/p}
        \right]^{1/q}<\infty,
        \]
        with the usual modification if $q=\infty$.

        \item[\textnormal{(iv)}] If $q<\infty$, assume in addition that $\varphi$ satisfies \eqref{eq:int-con}. The generalized Triebel--Lizorkin-type space $F^{s,\varphi}_{p,q}(\mathbb R^d)$ is defined as the set of all $f\in\mathcal S'(\mathbb R^d)$ such that
        \[
        \|f\|_{F^{s,\varphi}_{p,q}(\mathbb R^d)}
        :=\sup_{P\in\mathcal Q}\frac{\varphi(\ell(P))}{|P|^{1/p}}
        \left[\int_P\left(\sum_{j=\max\{j_P,0\}}^\infty 2^{jsq}
        |\mathcal F^{-1}(\eta_j\mathcal Ff)(x)|^q
        \right)^{p/q}\,dx\right]^{1/p}<\infty,
        \]
        with the usual modification if $q=\infty$.
    \end{enumerate}
\end{definition}

\smallskip
\noindent
\textit{Convention.} We use $\mathcal A^s_{\varphi,p,q}$ to denote either $\mathcal N^s_{\varphi,p,q}$ or $\mathcal E^s_{\varphi,p,q}$, with the additional assumption \eqref{eq:int-con} in the latter case when $q<\infty$.

\begin{remark}\label{rem:spaces-relation}
The generalized Besov--Morrey and Triebel--Lizorkin--Morrey spaces were introduced in \cite{NNS16}.
These spaces are independent of the choice of $\eta_0$ and $\eta$, with equivalent quasi-norms; cf.\ \cite[Theorem~1.4]{NNS16}.
Further properties of these spaces, including wavelet decompositions and embeddings, were investigated in \cite{HMS22,HLMS25}.

The generalized Besov-type and Triebel--Lizorkin-type spaces were introduced in \cite{HL23}.
In Definition~\ref{def:MA}{\rm(iii), (iv)} we follow the convention of \cite[Definition~2.5]{HLMS25}, where the Morrey-type factor in the quasi-norm in \cite{HL23} is replaced by $t^{-d/p}\varphi(t)$; cf.\ also \cite[Definition~2.5]{HMS26}.

If $\varphi(t)=t^{d/p}$ for $t>0$, then
\[
B_{p,q}^s(\mathbb R^d)
=\mathcal N_{\varphi,p,q}^s(\mathbb R^d)
=B^{s,\varphi}_{p,q}(\mathbb R^d)
\quad\text{and}\quad
F_{p,q}^s(\mathbb R^d)
=\mathcal E_{\varphi,p,q}^s(\mathbb R^d)
=F^{s,\varphi}_{p,q}(\mathbb R^d)
\]
with equivalent quasi-norms, where $B_{p,q}^s(\mathbb R^d)$ and $F_{p,q}^s(\mathbb R^d)$ are the classical Besov and Triebel--Lizorkin spaces, respectively.
We refer, for example, to \cite{Tri83,Tri92,Tri06,Tri20} for more details about these spaces.

If $\varphi(t)=t^{d/u}$ for $t>0$ and $0<p\le u<\infty$, then
\[
\mathcal N_{\varphi,p,q}^s(\mathbb R^d)
=\mathcal N_{u,p,q}^s(\mathbb R^d)
\quad\text{and}\quad
\mathcal E_{\varphi,p,q}^s(\mathbb R^d)
=\mathcal E_{u,p,q}^s(\mathbb R^d)
\]
with equivalent quasi-norms, where $\mathcal N_{u,p,q}^s(\mathbb R^d)$ and $\mathcal E_{u,p,q}^s(\mathbb R^d)$ are the Besov--Morrey spaces introduced in \cite{KY94} and the Triebel--Lizorkin--Morrey spaces introduced in \cite{TX05}, respectively.
We also refer to the surveys \cite{Sic12,Sic13}. Furthermore, for the same choice of $\varphi$, we have
\[
B^{s,\varphi}_{p,q}(\mathbb R^d)
=B^{s,\tau}_{p,q}(\mathbb R^d)
\quad\text{and}\quad
F^{s,\varphi}_{p,q}(\mathbb R^d)
=F^{s,\tau}_{p,q}(\mathbb R^d),
\qquad \tau=\frac1p-\frac1u,
\]
with equivalent quasi-norms, where $B^{s,\tau}_{p,q}(\mathbb R^d)$ and $F^{s,\tau}_{p,q}(\mathbb R^d)$ are the Besov-type and Triebel--Lizorkin-type spaces, respectively; see \cite{YSY10}.
\end{remark}

We next briefly recall the wavelet characterization of the generalized Besov--Morrey spaces $\mathcal N_{\varphi,p,q}^s(\mathbb R^d)$ proved in \cite[Theorem~3.1]{HMS22}.
Let $L\in\mathbb N$, and let $\psi_F, \psi_M \in C^L(\mathbb R)$ be a compactly supported Daubechies scaling wavelet and associated wavelet, respectively, and normalized in $L_2(\mathbb R)$.
Assume that
\[
\int_{\mathbb R}\psi_F(t)\,dt>0
\quad\text{and}\quad
\int_{\mathbb R}t^\ell\psi_M(t)\,dt=0,
\qquad \ell=0,\ldots,L-1.
\]
Let $G^\ast=\{F,M\}^d\setminus\{(F,\ldots,F)\}$.
For $G=(G_1,\ldots,G_d)\in G^\ast$, $j\in\mathbb N_0$ and $m\in\mathbb Z^d$, set
\[
\psi_m(x)=\prod_{r=1}^d\psi_F(x_r-m_r),\qquad
\psi^G_{j,m}(x)=2^{jd/2}\prod_{r=1}^d\psi_{G_r}(2^jx_r-m_r).
\]
Choose $L>\max\{(\lfloor 1+s\rfloor)_+,d/p-s\}$.
By \cite[Theorem~3.1]{HMS22}, the spaces $\mathcal N_{\varphi,p,q}^s(\mathbb R^d)$ admit a wavelet characterization in terms of the coefficients
\[
\lambda_m=(f,\psi_m),\qquad
\lambda_{j,m}^G=
2^{jd/2}(f,\psi_{j,m}^G).
\]
The corresponding synthesis formula is
\[
f=\sum_{m\in\mathbb Z^d}\lambda_m\psi_m
+\sum_{G\in G^\ast}\sum_{j=0}^\infty\sum_{m\in\mathbb Z^d}
 2^{-jd/2}\lambda^G_{j,m}\psi^G_{j,m},
\]
with unconditional convergence in $\mathcal S'(\mathbb R^d)$.
The pairings are understood in the sense of the wavelet characterization in \cite[Theorem~3.1]{HMS22}. The coefficient map is a linear isomorphism onto the full wavelet sequence space in \cite[(3.3)]{HMS22}. Its localized version will be used in Section~\ref{sec:general}.

Now we introduce the corresponding function spaces on bounded domains.
Throughout the paper, $\Omega$ denotes a nonempty bounded $C^\infty$ domain in $\mathbb R^d$.
Denote by $\mathcal D(\Omega)=C_0^\infty(\Omega)$ the set of all complex-valued infinitely differentiable functions with compact support in $\Omega$, and by $\mathcal D'(\Omega)$ the space of distributions on $\Omega$.
For $g\in\mathcal S'(\mathbb R^d)$, its restriction $g|_\Omega\in\mathcal D'(\Omega)$ is defined by
\[
(g|_\Omega)(\psi) =  g(\psi), \qquad \psi\in\mathcal D(\Omega),
\]
where $\psi$ is identified with its extension by zero to $\mathbb R^d$.

\begin{definition}\label{def:restriction}
    Let $0<p<\infty$, $0<q\le \infty$, $s\in\mathbb R$, and $\varphi\in\mathcal G_p$. Assume in addition that $\varphi$ satisfies \eqref{eq:int-con} when $q<\infty$ and $\mathcal A=\mathcal E$. The space $\mathcal A_{\varphi,p,q}^s(\Omega)$ is defined by
    \[
    \mathcal A_{\varphi,p,q}^s(\Omega):=
    \left\{f\in\mathcal D'(\Omega): f= g|_\Omega \text{ for some } g\in \mathcal A_{\varphi,p,q}^s(\mathbb R^d)\right\}
    \]
    endowed with the quasi-norm
    \[
    \|f\|_{\mathcal A_{\varphi,p,q}^s(\Omega)}:=\inf
    \left\{
    \|g\|_{\mathcal A_{\varphi,p,q}^s(\mathbb R^d)}: f = g|_\Omega, g\in \mathcal A_{\varphi,p,q}^s(\mathbb R^d)
    \right\}.
    \]
\end{definition}

\begin{remark}\label{rem:restriction}
    The classical Besov--Morrey and Triebel--Lizorkin--Morrey spaces on domains were studied by Sawano \cite{Saw10}.
    Their generalized counterparts and the associated trace and extension operators were investigated in \cite{IN19,MNS19}.
    For continuous and compact embeddings of Morrey smoothness spaces on bounded domains, we refer to \cite{HS13,HS20,HMS26}. Further results on related embedding problems, including nuclear embeddings, can be found in \cite{HS24}.

    The spaces $B^{s,\varphi}_{p,q}(\Omega)$ and $F^{s,\varphi}_{p,q}(\Omega)$ are defined in the same way by restriction of the corresponding spaces on $\mathbb R^d$; see \cite{HMS26} for details.
\end{remark}

%======================================================
\subsection{Entropy numbers}\label{ssec:en}
%======================================================

To quantify the compactness of the embeddings considered
in this paper, we study the asymptotic behavior of their
entropy numbers. We briefly recall the definition and
some properties that will be used in the sequel.

\begin{definition}\label{def:entropy}
Let $X$ and $Y$ be real or complex (quasi-)Banach spaces,
and let $T:X\to  Y$ be a bounded linear operator.
The $k$th (dyadic) entropy number of $T$ is defined by
\begin{equation}\label{eq:entropy-def}
e_k(T):=\inf\left\{\varepsilon>0:
T(B_X)\subset\bigcup_{m=1}^{2^{k-1}}
(y_m+\varepsilon B_Y),\quad y_m\in Y\right\},
\qquad k\in\mathbb N,
\end{equation}
where $B_X$ and $B_Y$ denote the closed unit balls
of $X$ and $Y$, respectively.
\end{definition}

\begin{remark}\label{rem:entropy}
We recall some standard properties of entropy numbers; see also \cite[Remark~2.14]{HS20}.
For the general theory in Banach spaces, we refer to
\cite[Chapter~2]{EE18}; for entropy numbers in quasi-Banach
spaces and their applications to function space embeddings,
see \cite[Chapters~1 and~3]{ET96}.

By Definition~\ref{def:entropy}, the entropy numbers are homogeneous, that is,
$e_k(\lambda T)=|\lambda|e_k(T)$ for every scalar $\lambda$,
and non-increasing, $e_{k+1}(T)\le e_k(T)$. Moreover,
\[
\lim_{k\to \infty}e_k(T)=0
\quad\text{if and only if}\quad T \text{ is compact}.
\]
They also satisfy the multiplicativity property
\[
e_{k_1+k_2-1}(T_2\circ T_1)
\le e_{k_1}(T_1)e_{k_2}(T_2),
\qquad k_1,k_2\in\mathbb N,
\]
for bounded linear operators $T_1:X\to  Y$ and $T_2:Y\to  Z$.

In particular, if $W,X,Y,Z$ are (quasi-)Banach spaces and $R\in\mathcal L(W,X)$,
$T\in\mathcal L(X,Y)$ and $S\in\mathcal L(Y,Z)$,
then
\begin{equation}\label{eq:entropy-ideal}
e_k(STR)\le
\|S\|_{\mathcal L(Y,Z)}
e_k(T)
\|R\|_{\mathcal L(W,X)},
\qquad k\in\mathbb N,
\end{equation}
where $\mathcal L(X,Y)$ denotes the space of bounded linear operators from $X$ into $Y$, endowed with the usual operator (quasi-)norm.
\end{remark}

%======================================================
\section{General estimates for entropy numbers}\label{sec:general}
%======================================================

In this section we first study the entropy numbers of embeddings between
finite-dimensional generalized Morrey sequence spaces. The
wavelet characterization then allows us to transfer these
estimates to the compact embedding \eqref{eq:main-embedding}
on bounded domains.

%======================================================
\subsection{Finite-dimensional estimates}\label{ssec:finite}
%======================================================

We first recall the finite-dimensional generalized Morrey sequence spaces introduced in \cite[Definition~4.1]{HS25}.

\begin{definition}\label{def:fd-seq}
    Let $0<p<\infty$, $j\in\mathbb N_0$,  $\varphi\in\mathcal G_p$, and
    $\mathcal K_j=\{k\in\mathbb Z^d: Q_{0,k}\subset Q_{-j,0}\}$. We define
    \[
    m_{\varphi,p}^{2^{jd}}=\left\{
    \lambda=\{\lambda_k\}_{k\in\mathcal K_j}\subset \mathbb C:
    \|\lambda\|_{m_{\varphi,p}^{2^{jd}}}<\infty
    \right\},
    \]
    where
    \begin{equation}\label{eq:finite-morrey}
        \|\lambda\|_{m_{\varphi,p}^{2^{jd}}}
        =
        \sup_{Q_{-\nu,m}\subset Q_{-j,0}}
        \varphi(2^\nu)
        \left(|Q_{-\nu,m}|^{-1}\sum_{k:Q_{0,k}\subset Q_{-\nu,m}}|\lambda_k|^p\right)^{1/p}
\end{equation}
and the supremum is taken over all $\nu\in\mathbb N_0$ and $m\in\mathbb Z^d$ such that $Q_{-\nu,m}\subset Q_{-j,0}$.
\end{definition}

\begin{remark}\label{rem:GpD-explain}
    In \cite{HS25}, the corresponding Morrey functions $\varphi$ belong to the class $\mathcal G_p(\mathbb D)$, where $\mathbb D:=\{2^j: j\in\mathbb N_0\}$.
    As observed in \cite[(2.24)]{HS25}, every function in $\mathcal G_p(\mathbb D)$ is the restriction to $\mathbb D$ of some function in $\mathcal G_p$.
    Since the Morrey functions considered here belong to $\mathcal G_p$, the corresponding finite-dimensional spaces are defined using their restrictions to $\mathbb D$.

If $\varphi(t)=t^{d/u}$, $t>0$, with
$0<p\le u<\infty$, then
$m_{\varphi,p}^{2^{jd}}$ coincides with the
classical finite-dimensional Morrey sequence
space $m_{u,p}^{2^{jd}}$; see
\cite{HS20,HS20s}.

\end{remark}

We next recall two elementary norm identities and some classical results on entropy numbers of finite-dimensional embeddings.

\begin{lemma}\label{lem:endpoints}
    Let $j\in\mathbb N_0$, $0<p<\infty$ and $\varphi\in\mathcal G_p$. Then
    \begin{equation}\label{eq:endpoints}
    \left\|\operatorname{id}: m_{\varphi,p}^{2^{jd}}\hookrightarrow \ell_p^{2^{jd}}\right\|=\frac{2^{jd/p}}{\varphi(2^{j})},
    \qquad
    \left\|\operatorname{id}: \ell_\infty^{2^{jd}}\hookrightarrow m_{\varphi,p}^{2^{jd}}\right\|=\varphi(2^j).
\end{equation}
\end{lemma}

\begin{proof}
Recall that $m_{\varphi,p}^{2^{jd}}$ coincides
isometrically with $\ell_p^{2^{jd}}$ if
$\varphi(t)=t^{d/p}$, and with
$\ell_\infty^{2^{jd}}$ if $\varphi\equiv1$.
The assertions thus follow from
\cite[Proposition~4.2]{HS25} with $p_1=p_2=p$,
taking $\varphi_2(t)=t^{d/p}$ for the first
identity and $\varphi_1\equiv1$ for the second.
\end{proof}

\begin{lemma}\label{lem:Schuett}
Let $0<p<\infty$ and $N\in\mathbb N$. Then
\begin{equation}\label{eq:finite-lp-large}
e_k(\operatorname{id}:\ell_p^N\hookrightarrow\ell_\infty^N)
\sim N^{-1/p}2^{-\frac{k}{2N}},
\qquad k\ge 2N,
\end{equation}
and
\begin{equation}\label{eq:finite-lp-reverse}
e_k(\operatorname{id}:\ell_\infty^N\hookrightarrow\ell_p^N)
\sim N^{1/p}2^{-\frac{k}{2N}},
\qquad k\in\mathbb N.
\end{equation}
Moreover,
\begin{equation}\label{eq:finite-lp-middle}
e_k(\operatorname{id}:\ell_p^N\hookrightarrow\ell_\infty^N)
\sim
\left(
\frac{\log(1+N/k)}{k}
\right)^{1/p},
\qquad \log(2N)\le k\le 2N.
\end{equation}
In all cases, the equivalence constants depend
only on $p$.
\end{lemma}

\begin{proof}
These results on entropy numbers go back
to Sch\"utt \cite{Schuett84} in the Banach case;
see also \cite{ET96,Tri97} for the quasi-Banach case.
In the complex setting, \eqref{eq:finite-lp-large}
and \eqref{eq:finite-lp-middle} follow from
\cite[(2.14)]{HS20} with $p_1=p$ and $p_2=\infty$,
whereas \eqref{eq:finite-lp-reverse} follows from
\cite[(2.15)]{HS20} with $p_1=\infty$ and $p_2=p$.
\end{proof}

Combining the above two lemmas with the ideal property
\eqref{eq:entropy-ideal}, we obtain the following result.

\begin{proposition}\label{prop:finite}
Let $0<p_i<\infty$, $\varphi_i\in\mathcal G_{p_i}$,
$i=1,2$, and $j\in\mathbb N_0$. Let
\[
\operatorname{id}_j:
m_{\varphi_1,p_1}^{2^{jd}}
\hookrightarrow
m_{\varphi_2,p_2}^{2^{jd}}
\]
denote the compact identity operator. Then
\begin{equation}\label{eq:finite-ent}
e_k(\operatorname{id}_j)
\sim
\frac{\varphi_2(2^j)}{\varphi_1(2^j)}
2^{-\frac{k}{2^{jd+1}}},
\qquad k\ge 2^{jd+1},
\end{equation}
with equivalence constants depending only on
$p_1,p_2$ and $d$.
Moreover, the corresponding lower estimate holds
for all $k\in\mathbb N$.
\end{proposition}

\begin{proof}
For the upper estimate, we use the factorization
\[
m_{\varphi_1,p_1}^{2^{jd}}
\hookrightarrow\ell_{p_1}^{2^{jd}}
\hookrightarrow\ell_\infty^{2^{jd}}
\hookrightarrow m_{\varphi_2,p_2}^{2^{jd}}.
\]
Then the ideal property \eqref{eq:entropy-ideal},
Lemma~\ref{lem:endpoints} and
\eqref{eq:finite-lp-large} imply that, for
$k\ge 2^{jd+1}$,
\[
e_k(\operatorname{id}_j)
\le
\frac{2^{jd/p_1}}{\varphi_1(2^j)}
e_k(\operatorname{id}:
\ell_{p_1}^{2^{jd}}\hookrightarrow\ell_\infty^{2^{jd}})
\varphi_2(2^j)
\le
c_1\frac{\varphi_2(2^j)}{\varphi_1(2^j)}
2^{-\frac{k}{2^{jd+1}}},
\]
which is the required upper estimate.

For the lower estimate, we factor the natural embedding
$\ell_\infty^{2^{jd}}\hookrightarrow
\ell_{p_2}^{2^{jd}}$
through $\operatorname{id}_j$, namely,
\[
\ell_\infty^{2^{jd}}
\hookrightarrow m_{\varphi_1,p_1}^{2^{jd}}
\xhookrightarrow{\operatorname{id}_j}
m_{\varphi_2,p_2}^{2^{jd}}
\hookrightarrow\ell_{p_2}^{2^{jd}}.
\]
Applying \eqref{eq:entropy-ideal},
Lemma~\ref{lem:endpoints} and
\eqref{eq:finite-lp-reverse}, we obtain
\[
c_2 2^{jd/p_2}2^{-\frac{k}{2^{jd+1}}}
\le
e_k(\operatorname{id}:
\ell_\infty^{2^{jd}}\hookrightarrow\ell_{p_2}^{2^{jd}})
\le
\varphi_1(2^j)e_k(\operatorname{id}_j)
\frac{2^{jd/p_2}}{\varphi_2(2^j)}
\]
for all $k\in\mathbb N$.
Consequently,
\[
e_k(\operatorname{id}_j)
\ge
c_2\frac{\varphi_2(2^j)}{\varphi_1(2^j)}
2^{-\frac{k}{2^{jd+1}}},
\qquad k\in\mathbb N.
\]
This completes the proof.
\end{proof}

\begin{remark}\label{rem:finite-classical}
Let $0<p_i\le u_i<\infty$ and
$\varphi_i(t)=t^{d/u_i}$, $t>0$, $i=1,2$.
Then the spaces $m_{\varphi_i,p_i}^{2^{jd}}$
coincide with the classical Morrey sequence spaces
$m_{u_i,p_i}^{2^{jd}}$ considered in
\cite[Section~3]{HS20}.
Since
\[
\frac{\varphi_2(2^j)}{\varphi_1(2^j)}
=2^{jd(1/u_2-1/u_1)},
\]
Proposition~\ref{prop:finite} yields
\[
e_k(\operatorname{id}_j)
\sim
2^{jd(1/u_2-1/u_1)}
2^{-\frac{k}{2^{jd+1}}},
\qquad k\ge 2^{jd+1},
\]
which corresponds to \cite[Lemma~3.5]{HS20}
in the complex setting.
Under $u_2<p_1$,
this equivalence holds for all $k\in\mathbb N$,
as shown in \cite[Lemma~3.6]{HS20}.

Moreover, for arbitrary $\varphi_i\in\mathcal G_{p_i}$,
$i=1,2$, we observe that
\eqref{eq:finite-ent} yields
\begin{equation}\label{eq:finite-entropy-ideal}
\sup_{k\ge 2^{jd+1}}
k^{1/r}e_k(\operatorname{id}_j)
\sim
2^{jd/r}
\frac{\varphi_2(2^j)}{\varphi_1(2^j)},\qquad 0<r<\infty
\end{equation}
with equivalence constants independent of $j$.
Indeed, the upper estimate follows from
\[
\sup_{k\ge 2^{jd+1}}
k^{1/r}2^{-\frac{k}{2^{jd+1}}}
\lesssim 2^{jd/r},
\]
whereas the lower estimate is obtained by
taking $k=2^{jd+1}$.
In the classical case, \eqref{eq:finite-entropy-ideal}
reduces to
\[
\sup_{k\ge 2^{jd+1}}
k^{1/r}e_k(\operatorname{id}_j)
\sim
2^{jd(1/r+1/u_2-1/u_1)},
\]
cf.\ \cite[(3.13)]{HS20}.
\end{remark}

Now we recall the sequence spaces on cubes introduced in
\cite{HMS26}; cf.\ \cite{HMS22} for their counterparts
on $\mathbb R^d$. It is convenient to express the equivalent
quasi-norm in \cite[Lemma~3.3]{HMS26} in terms of its
finite-dimensional components.

Let $0<p<\infty$, $\varphi\in\mathcal G_p$ and
$Q_{0,0}=[0,1)^d$. For $j\in\mathbb N_0$, we denote
by $E_{\varphi,p}^{(j)}$ the space of all sequences
$\lambda_j=\{\lambda_{j,m}\}_{m:\,Q_{j,m}\subset Q_{0,0}}\subset\mathbb C$,
equipped with the quasi-norm
\begin{equation}\label{eq:block}
\|\lambda_j\|_{E_{\varphi,p}^{(j)}}
:=
\sup_{\substack{0\le\nu\le j\\
Q_{\nu,k}\subset Q_{0,0}}}
\varphi(2^{-\nu})2^{(\nu-j)d/p}
\left(
\sum_{m:\,Q_{j,m}\subset Q_{\nu,k}}
|\lambda_{j,m}|^p
\right)^{1/p}.
\end{equation}

Let, in addition, $s\in\mathbb R$ and
$0<q\le\infty$. By \cite[Lemma~3.3]{HMS26},
the sequence space $n_{\varphi,p,q}^s(Q_{0,0})$
can be equivalently equipped with the quasi-norm
\begin{equation}\label{eq:seq}
\|\lambda\|_{n_{\varphi,p,q}^s(Q_{0,0})}
:=
\left(
\sum_{j=0}^{\infty}
2^{jsq}\|\lambda_j\|_{E_{\varphi,p}^{(j)}}^q
\right)^{1/q},
\end{equation}
with the usual modification if $q=\infty$.

In what follows, we shall use this equivalent
quasi-norm. To apply the finite-dimensional entropy
estimates obtained above, we establish the
relationship between the spaces $E_{\varphi,p}^{(j)}$
and $m_{\varphi,p}^{2^{jd}}$ as below.

\begin{lemma}\label{lem:rescale}
Let $0<p<\infty$, $\varphi\in\mathcal G_p$, and $j\in\mathbb N_0$. Let
\[
\psi_j(t):=\frac{\varphi(2^{-j}t)}
{\varphi(2^{-j})},\qquad t>0.
\]
Then $\psi_j\in\mathcal G_p$, $\psi_j(1)=1$, and
\begin{equation}\label{eq:rescale}
\|\lambda\|_{E_{\varphi,p}^{(j)}}
=\varphi(2^{-j})
\|\lambda\|_{m_{\psi_j,p}^{2^{jd}}}
\end{equation}
for all $\lambda\in E_{\varphi,p}^{(j)}$.
\end{lemma}

\begin{proof}
It follows from \eqref{eq:Gp} that
\[
1\le \frac{\psi_j(R)}{\psi_j(r)}
=\frac{\varphi(2^{-j}R)}{\varphi(2^{-j}r)}
\le \left(\frac Rr\right)^{d/p},
\qquad 0<r\le R<\infty.
\]
Hence $\psi_j\in\mathcal G_p$ and, clearly,
$\psi_j(1)=1$.

For fixed $j$, write $\lambda_m=\lambda_{j,m}$.
To prove \eqref{eq:rescale}, observe that the
dilation $x\mapsto 2^jx$ maps $Q_{0,0}$ onto
$Q_{-j,0}$, $Q_{j,m}$ onto $Q_{0,m}$ and
$Q_{\nu,k}$ onto $Q_{\nu-j,k}$.
Setting $\mu=j-\nu$, we obtain
\[
Q_{j,m}\subset Q_{\nu,k}\subset Q_{0,0}
\quad\text{ if and only if }\quad
Q_{0,m}\subset Q_{-\mu,k}\subset Q_{-j,0}.
\]
Moreover,
\[
\varphi(2^{-\nu})
=\varphi(2^{-j})\psi_j(2^\mu)
\quad\text{and}\quad
2^{(\nu-j)d/p}=|Q_{-\mu,k}|^{-1/p}.
\]
Consequently, by \eqref{eq:block} and
\eqref{eq:finite-morrey},
\begin{align*}
\|\lambda\|_{E_{\varphi,p}^{(j)}}
&=\varphi(2^{-j})
\sup_{Q_{-\mu,k}\subset Q_{-j,0}}
\psi_j(2^\mu)
\left(
|Q_{-\mu,k}|^{-1}
\sum_{m:Q_{0,m}\subset Q_{-\mu,k}}
|\lambda_m|^p
\right)^{1/p}\\
&=\varphi(2^{-j})
\|\lambda\|_{m_{\psi_j,p}^{2^{jd}}},
\end{align*}
which proves \eqref{eq:rescale}.
\end{proof}

Combining Proposition~\ref{prop:finite} with
Lemma~\ref{lem:rescale}, we obtain the following result.

\begin{proposition}\label{prop:physical}
Let $0<p_i<\infty$, $\varphi_i\in\mathcal G_{p_i}$,
$i=1,2$, and $j\in\mathbb N_0$. Let
\[
\operatorname{id}_{E,j}:
E_{\varphi_1,p_1}^{(j)}
\hookrightarrow
E_{\varphi_2,p_2}^{(j)}
\]
denote the compact identity operator. Then
\begin{equation}\label{eq:physical}
e_k(\operatorname{id}_{E,j})
\sim 2^{-\frac{k}{2^{jd+1}}},
\qquad k\ge 2^{jd+1},
\end{equation}
with equivalence constants depending only on
$p_1,p_2$ and $d$. Moreover, the corresponding
lower estimate holds for all $k\in\mathbb N$.
\end{proposition}

\begin{proof}
For $i=1,2$, let
\[
\psi_{i,j}(t)
=\frac{\varphi_i(2^{-j}t)}
{\varphi_i(2^{-j})},
\qquad t>0.
\]
By Lemma~\ref{lem:rescale},
\[
e_k(\operatorname{id}_{E,j})
=
\frac{\varphi_2(2^{-j})}{\varphi_1(2^{-j})}
e_k\left(
\operatorname{id}:
m_{\psi_{1,j},p_1}^{2^{jd}}
\hookrightarrow m_{\psi_{2,j},p_2}^{2^{jd}}
\right).
\]
Applying Proposition~\ref{prop:finite}, we obtain,
for $k\ge 2^{jd+1}$,
\[
e_k(\operatorname{id}_{E,j})
\sim
\frac{\varphi_2(2^{-j})}{\varphi_1(2^{-j})}
\frac{\psi_{2,j}(2^j)}{\psi_{1,j}(2^j)}
2^{-\frac{k}{2^{jd+1}}}
=
\frac{\varphi_2(1)}{\varphi_1(1)}
2^{-\frac{k}{2^{jd+1}}}
=
2^{-\frac{k}{2^{jd+1}}},
\]
where the last equality follows from $\varphi_1(1)=\varphi_2(1)=1$.
The lower estimate for all $k\in\mathbb N$
follows analogously from
Proposition~\ref{prop:finite}.
\end{proof}

While the entropy numbers in \eqref{eq:physical} for
$k\ge 2^{jd+1}$ are, up to equivalence, independent of
the particular choice of the Morrey functions, the operator norm of
$\operatorname{id}_{E,j}$ depends on their
behavior near the origin. More precisely,
we have the following result.

\begin{proposition}\label{prop:block-norm}
Let $0<p_i<\infty$, $\varphi_i\in\mathcal G_{p_i}$,
$i=1,2$, and $j\in\mathbb N_0$. Let
$\rho=\min\{1,p_1/p_2\}$. Then
\begin{equation}\label{eq:block-norm}
\|\operatorname{id}_{E,j}\|\sim
\varphi_1(2^{-j})^{\rho-1}
\sup_{0\le\nu\le j}
\frac{\varphi_2(2^{-\nu})}
{\varphi_1(2^{-\nu})^\rho},
\end{equation}
with equivalence constants independent of $j$.
Moreover, if $p_1\ge p_2$, the equivalence in
\eqref{eq:block-norm} becomes an equality.
\end{proposition}

\begin{proof}
With $\psi_{i,j}$ as in the proof of Proposition~\ref{prop:physical}, Lemma~\ref{lem:rescale} and
\cite[Proposition~4.2]{HS25} give
\begin{align*}
\|\operatorname{id}_{E,j}\|
&=\frac{\varphi_2(2^{-j})}{\varphi_1(2^{-j})}
\left\|\operatorname{id}:
m_{\psi_{1,j},p_1}^{2^{jd}}
\hookrightarrow m_{\psi_{2,j},p_2}^{2^{jd}}\right\|\\
&\sim
\frac{\varphi_2(2^{-j})}{\varphi_1(2^{-j})}
\sup_{0\le\mu\le j}
\frac{\psi_{2,j}(2^\mu)}{\psi_{1,j}(2^\mu)^\rho}\\
&=
\varphi_1(2^{-j})^{\rho-1}
\sup_{0\le\nu\le j}
\frac{\varphi_2(2^{-\nu})}{\varphi_1(2^{-\nu})^\rho}.
\end{align*}
If $p_1\ge p_2$, the equivalence above becomes
an equality by \cite[(4.3)]{HS25}.
\end{proof}

%======================================================
\subsection{Entropy numbers of embeddings on bounded domains}
%======================================================

We now relate the entropy numbers of the compact embedding
\eqref{eq:main-embedding} to those of the corresponding
sequence space embedding on the unit cube. Our approach
is based on the localization argument in \cite[Section~4]{HS20};
cf.\ also the proof of \cite[Theorem~4.1]{HMS26}.

\begin{lemma}\label{lem:localization}
Consider the compact embedding
$\operatorname{id}_{\mathcal N}$ in
\eqref{eq:main-embedding}. Then the corresponding
embedding
\[
\operatorname{id}_n:
n^{s_1}_{\varphi_1,p_1,q_1}(Q_{0,0})
\hookrightarrow
n^{s_2}_{\varphi_2,p_2,q_2}(Q_{0,0})
\]
is compact. Moreover, there exists $A\in\mathbb N$
such that
\begin{equation}\label{eq:unit-domain-transfer}
e_k(\operatorname{id}_n)
\lesssim
e_k(\operatorname{id}_{\mathcal N})
\lesssim
e_{\lfloor k/A\rfloor}(\operatorname{id}_n),
\qquad k\ge A,
\end{equation}
where the lower estimate holds for all
$k\in\mathbb N$.
\end{lemma}

\begin{proof}
By \cite[Theorems~3.10 and~4.1]{HMS26},
$\operatorname{id}_n$ is compact.
We write
\[
\mathcal N_i(\Omega)
=\mathcal N^{s_i}_{\varphi_i,p_i,q_i}(\Omega),
\qquad
n_i(Q)=n^{s_i}_{\varphi_i,p_i,q_i}(Q),
\quad i=1,2,
\]
where the latter spaces are equipped with the
equivalent quasi-norms as in \eqref{eq:seq}.

Let $Q$ be a dyadic cube of side length $2^a$,
$a\in\mathbb Z$. Rescaling $Q$ onto $Q_{0,0}$
transforms the levels $j\ge\max\{0,-a\}$ into
the levels $j+a\ge\max\{0,a\}$.
Since, by \eqref{eq:Gp}, $\varphi_i(2^at)\sim\varphi_i(t)$ for $t>0$, and
$2^{js_i}=2^{-as_i}2^{(j+a)s_i}$,
$i=1,2$, the spaces $n_i(Q)$ can be identified,
up to equivalent quasi-norms, with the subspaces
of $n_i(Q_{0,0})$ corresponding to levels
$\ell\ge\max\{0,a\}$.

We use a common bounded extension operator
$\operatorname{Ext}$ for both function spaces,
cf.\ \cite[Theorem~5.4]{IN19}, and a common
wavelet isomorphism $T$ with sufficiently regular
compactly supported Daubechies wavelets,
cf.\ \cite[Theorem~3.1]{HMS22}.
As usual, $\operatorname{re}$ denotes the
restriction operator to $\Omega$.

Since $\Omega$ is bounded and the wavelets are
compactly supported, all cubes associated with
wavelets and scaling functions whose supports
intersect $\Omega$ lie in a bounded neighborhood
of $\Omega$. By translation invariance, we may
assume that this neighborhood is contained in a
dyadic cube $Q_{\mathrm{out}}$ of side length
at least one.

Let $\widetilde n_i(Q_{\mathrm{out}})$ be
the corresponding full wavelet sequence spaces,
including all wavelet types and scaling-function
coefficients, cf.\ \cite[(3.3)]{HMS22},
and let $P_{\mathrm{out}}$ be the projection
onto the coefficients associated with
$Q_{\mathrm{out}}$.
Since the discarded wavelets and scaling functions
vanish on $\Omega$, the following diagram is
commutative:
\begin{equation}\label{eq:localization-factor}
\begin{tikzcd}[column sep=large,row sep=large]
\mathcal N_1(\Omega)
\arrow[r,"\operatorname{id}_{\mathcal N}"]
\arrow[d,"P_{\mathrm{out}}\circ T\circ
\operatorname{Ext}"']
&
\mathcal N_2(\Omega)
\\
\widetilde n_1(Q_{\mathrm{out}})
\arrow[r,"\widetilde I_{\mathrm{out}}"']
&
\widetilde n_2(Q_{\mathrm{out}})
\arrow[u,"\operatorname{re}\circ T^{-1}"']
\end{tikzcd}
\end{equation}
where $\widetilde I_{\mathrm{out}}$ denotes the
corresponding compact embedding.

Conversely, fix one wavelet type $G\in G^\ast$.
Since the wavelets are compactly supported and their supports
have diameter bounded by a constant times $2^{-j}$, we can
choose a dyadic cube $Q_{\mathrm{in}}$ of
sufficiently small side length $2^{-j_0}$,
$j_0\in\mathbb N_0$, with
$\overline{Q_{\mathrm{in}}}\subset\Omega$,
such that
\[
\operatorname{supp}\psi_{j,m}^G\subset\Omega
\quad\text{for}\quad
Q_{j,m}\subset Q_{\mathrm{in}},\quad j\ge j_0.
\]
Let $P_{\mathrm{in}}$ denote the projection onto
these coefficients. Since these wavelets are supported in the interior of $\Omega$,
the corresponding wavelet coefficients are independent of the
choice of extension, and we obtain the commutative
diagram
\begin{equation}\label{eq:localization-factor-lower}
\begin{tikzcd}[column sep=large,row sep=large]
n_1(Q_{\mathrm{in}})
\arrow[r,"I_{\mathrm{in}}"]
\arrow[d,"\operatorname{re}\circ T^{-1}"']
&
n_2(Q_{\mathrm{in}})
\\
\mathcal N_1(\Omega)
\arrow[r,"\operatorname{id}_{\mathcal N}"']
&
\mathcal N_2(\Omega)
\arrow[u,"P_{\mathrm{in}}\circ T\circ
\operatorname{Ext}"']
\end{tikzcd}
\end{equation}
where $I_{\mathrm{in}}$ denotes the corresponding
compact embedding.

In both diagrams, the localized sequences are
identified with their zero extensions.
All auxiliary operators are bounded by the
extension theorem, the wavelet characterization
and \eqref{eq:Gp}; cf.\
\cite[Lemma~3.3]{HMS26}.
Hence the ideal property \eqref{eq:entropy-ideal}
yields
\begin{equation}\label{eq:domain-transfer}
e_k(I_{\mathrm{in}})
\lesssim e_k(\operatorname{id}_{\mathcal N})
\lesssim e_k(\widetilde I_{\mathrm{out}}),
\qquad k\in\mathbb N.
\end{equation}

By the above rescaling argument,
\[
e_k(I_{\mathrm{in}})
\sim e_k(\operatorname{id}_n),
\qquad k\in\mathbb N.
\]
Moreover, up to equivalent quasi-norms,
$\widetilde I_{\mathrm{out}}$ is a finite product
of restrictions of $\operatorname{id}_n$ and
a finite-dimensional embedding corresponding
to the scaling-function coefficients.
In particular, both localized embeddings are compact.

The finite-dimensional embedding factors through a sufficiently
large fixed level of $\operatorname{id}_n$, by bounded linear
injections and projections between finite-dimensional spaces.
Each remaining factor is a restriction to a collection of levels,
so its entropy numbers are bounded by those of $\operatorname{id}_n$
up to a constant. Taking products of coverings of the finitely many
factors yields
\[
e_{Ak}(\widetilde I_{\mathrm{out}})
\lesssim e_k(\operatorname{id}_n),
\qquad k\in\mathbb N,
\]
for some $A\in\mathbb N$.
Now \eqref{eq:unit-domain-transfer} follows from
\eqref{eq:domain-transfer} and the monotonicity
of entropy numbers.
\end{proof}

We need the following elementary norm formula for diagonal operators; see also \cite{Fis20}.

\begin{lemma}\label{lem:multiplier}
For $0<q_1,q_2\le\infty$, put
\begin{equation}\label{eq:qstar}
\frac1{q_*}
=\left(\frac1{q_2}-\frac1{q_1}\right)_+.
\end{equation}
Then, for any nonnegative sequence
$b=(b_j)_{j\in\mathbb N_0}$,
\begin{equation}\label{eq:multiplier}
\sup_{\|a\|_{\ell_{q_1}}\le1}
\|(b_ja_j)_j\|_{\ell_{q_2}}
=\|b\|_{\ell_{q_*}},
\end{equation}
where either side may be infinite.
\end{lemma}

\begin{proof}
If $q_1\le q_2$, the upper estimate follows from
$\ell_{q_1}\hookrightarrow\ell_{q_2}$, and the reverse inequality
is obtained by testing on the unit vectors. If $q_2<q_1<\infty$,
H\"older's inequality with exponents $q_1/q_2$ and $q_*/q_2$
gives the upper estimate, and equality for finitely supported
nonzero $b$ follows by taking
$a_j=b_j^{q_*/q_1}/\|b\|_{\ell_{q_*}}^{q_*/q_1}$.
The general case follows by truncation. If $q_2<q_1=\infty$,
then $q_*=q_2$ and $\|(b_ja_j)_j\|_{\ell_{q_2}}\le
\|b\|_{\ell_{q_2}}\|a\|_{\ell_\infty}$. Equality in
\eqref{eq:multiplier} follows by taking $a_j=1$
for all $j\in\mathbb N_0$.
\end{proof}

The following lemma provides upper and lower estimates
for the entropy numbers of block-diagonal operators;
cf.\ the decomposition used in the proof of
\cite[Proposition~3.9]{HS20}.

\begin{lemma}\label{lem:allocation}
Let $0<q_1,q_2\le\infty$ and let $X_j,Y_j$,
$j\in\mathbb N_0$, be {\rm (}quasi-{\rm )}Banach spaces
whose quasi-triangle constants are uniformly bounded in $j$.
Let
\[
T=\operatorname{diag}(T_j):
\ell_{q_1}(X_j)\to
\ell_{q_2}(Y_j)
\]
be a bounded block-diagonal operator, where
$T_j:X_j\to Y_j$ are bounded linear
operators. Let $q_*$ be given by \eqref{eq:qstar}.
Then the following assertions hold.

\begin{itemize}
\item[\rm(i)] For any finite subset
$F\subset\mathbb N_0$ and integers
$k_j\in\mathbb N$, $j\in F$, we have
\begin{equation}\label{eq:allocation}
e_{1+\sum_{j\in F}(k_j-1)}(T)
\lesssim
\|(e_{k_j}(T_j))_{j\in F}\|_{\ell_{q_2}}
+\|(\|T_j\|)_{j\notin F}\|_{\ell_{q_*}},
\end{equation}
where $\|T_j\|=\|T_j\|_{\mathcal L(X_j,Y_j)}$.
The implicit constant depends only on $q_2$.

\item[\rm(ii)] For every $k\in\mathbb N$, we have
\begin{equation}\label{eq:diagonal-lower}
e_k(T)\ge
\|(e_k(T_j))_{j\in\mathbb N_0}\|_{\ell_{q_*}}.
\end{equation}
\end{itemize}
\end{lemma}

\begin{proof}

\textit{Step 1}. We first show (i).
For $j\in F$ and $\varepsilon_j>e_{k_j}(T_j)$,
there exist $y_{j,l}\in Y_j$,
$l=1,\ldots,2^{k_j-1}$, such that
\[
T_j(B_{X_j})
\subset
\bigcup_{l=1}^{2^{k_j-1}}
(y_{j,l}+\varepsilon_jB_{Y_j}).
\]
Consider all sequences $y=(y_j)_{j\in\mathbb N_0}$
of the form
\[
y_j=
\begin{cases}
y_{j,l_j},\quad l_j=1,\ldots,2^{k_j-1},
& j\in F,\\
0,&j\notin F.
\end{cases}
\]
Since for each $j\in F$ there are at most
$2^{k_j-1}$ choices for $y_j$, and these choices
are independent, we obtain at most
\[
\prod_{j\in F}2^{k_j-1}
=2^{\sum_{j\in F}(k_j-1)}
\]
distinct sequences $y$. Since $F$ is finite and
$y_j=0$ for $j\notin F$, all these sequences
belong to $\ell_{q_2}(Y_j)$.

For any $x=(x_j)_{j\in\mathbb N_0}
\in B_{\ell_{q_1}(X_j)}$, we have
$\|x_j\|_{X_j}\le1$ for all $j\in\mathbb N_0$.
Hence we can choose $y$ of the above form such that $\|T_jx_j-y_j\|_{Y_j}\le\varepsilon_j$, $j\in F$. 
Consequently,
\[
\|(T_jx_j-y_j)_{j\in F}\|_{\ell_{q_2}(Y_j)}
\le\|(\varepsilon_j)_{j\in F}\|_{\ell_{q_2}}.
\]
On the other hand, by \eqref{eq:multiplier},
\[
\|(T_jx_j)_{j\notin F}\|_{\ell_{q_2}(Y_j)}
\le
\|(\|T_j\|\|x_j\|_{X_j})_{j\notin F}\|_{\ell_{q_2}}
\le
\|(\|T_j\|)_{j\notin F}\|_{\ell_{q_*}}.
\]
Combining these two estimates, we obtain
\[
\|Tx-y\|_{\ell_{q_2}(Y_j)}
\lesssim
\|(\varepsilon_j)_{j\in F}\|_{\ell_{q_2}}
+\|(\|T_j\|)_{j\notin F}\|_{\ell_{q_*}},
\]
with a constant depending only on $q_2$.
Letting $\varepsilon_j\downarrow e_{k_j}(T_j)$,
$j\in F$, we obtain \eqref{eq:allocation}.

\textit{Step 2}. We now prove (ii).
Let $F\subset\mathbb N_0$ be finite and let
$a_j\ge0$, $j\in F$, with
$\|(a_j)_{j\in F}\|_{\ell_{q_1}}\le1$.
For fixed $0<\varepsilon<1$, consider arbitrary
elements
\[
y^l=(y_j^l)_{j\in\mathbb N_0}
\in\ell_{q_2}(Y_j),
\qquad l=1,\ldots,2^{k-1}.
\]
For every $j\in F$ with $a_j>0$ and $e_k(T_j)>0$,
the set $T_j(B_{X_j})$ cannot be covered by
$2^{k-1}$ balls of radius
$(1-\varepsilon)e_k(T_j)$.
Taking $a_j^{-1}y_j^l$, $l=1,\ldots,2^{k-1}$,
as the centers of these balls, we can choose
$x_j\in B_{X_j}$ such that
\[
\|a_jT_jx_j-y_j^l\|_{Y_j}
>(1-\varepsilon)a_je_k(T_j),
\qquad l=1,\ldots,2^{k-1}.
\]
For the remaining indices in $F$, put $x_j=0$.

Since $\|(a_j)_{j\in F}\|_{\ell_{q_1}}\le1$,
the sequence
\[
x=(x_j')_{j\in\mathbb N_0},
\qquad
x_j'=
\begin{cases}
a_jx_j,&j\in F,\\
0,&j\notin F,
\end{cases}
\]
belongs to $B_{\ell_{q_1}(X_j)}$.
Moreover, for every $l=1,\ldots,2^{k-1}$,
\[
\|Tx-y^l\|_{\ell_{q_2}(Y_j)}
\ge
\|(a_jT_jx_j-y_j^l)_{j\in F}\|_{\ell_{q_2}(Y_j)}
\ge
(1-\varepsilon)
\|(a_je_k(T_j))_{j\in F}\|_{\ell_{q_2}}.
\]
Since the elements $y^l$ were arbitrary, it follows
that
\[
e_k(T)\ge
(1-\varepsilon)
\|(a_je_k(T_j))_{j\in F}\|_{\ell_{q_2}}.
\]
Taking the supremum over all non-negative sequences
$(a_j)_{j\in F}$ with
$\|(a_j)_{j\in F}\|_{\ell_{q_1}}\le1$
and applying \eqref{eq:multiplier}, we obtain
\[
e_k(T)\ge
(1-\varepsilon)
\|(e_k(T_j))_{j\in F}\|_{\ell_{q_*}}.
\]
Letting $\varepsilon\downarrow0$ and then taking
$F=\{0,\ldots,N\}$ with $N\to\infty$,
we arrive at \eqref{eq:diagonal-lower}.
\end{proof}

Recall that $\rho=\min\{1,p_1/p_2\}$. We put
\begin{equation}\label{eq:Wj}
W_j=2^{-j(s_1-s_2)}\varphi_1(2^{-j})^{\rho-1}
\sup_{0\le\nu\le j}
\frac{\varphi_2(2^{-\nu})}
{\varphi_1(2^{-\nu})^\rho},
\qquad j\in\mathbb N_0.
\end{equation}
According to \cite[Theorem~4.1]{HMS26}, the embedding
\eqref{eq:main-embedding} is continuous if and only if
\[
(W_j)_{j\in\mathbb N_0}\in\ell_{q_*}.
\]
Moreover, it is compact if and only if
\[
\begin{cases}
(W_j)_{j\in\mathbb N_0}\in\ell_{q_*},
& q_1>q_2,\\
\displaystyle\lim_{j\to \infty}W_j=0,
& q_1\le q_2.
\end{cases}
\]

Taking $\nu=0$ in \eqref{eq:Wj} and recalling that
$\varphi_i(1)=1$, $i=1,2$, and $\varphi_1(2^{-j})\le1$,
we obtain $W_j\ge 2^{-j(s_1-s_2)}$. Hence compactness requires
$s_1>s_2$. We now establish general upper and lower estimates
for the entropy numbers of \eqref{eq:main-embedding}.

\begin{theorem}\label{thm:global}
Let $s_i\in\mathbb R$, $0<p_i<\infty$,
$0<q_i\le\infty$ and $\varphi_i\in\mathcal G_{p_i}$,
$i=1,2$. Assume that $s_1>s_2$ and that
the embedding $\operatorname{id}_{\mathcal N}$ in
\eqref{eq:main-embedding} is compact.
Then there exists a positive constant $C_0$
such that, for every sufficiently large
$J\in\mathbb N_0$,
\begin{equation}\label{eq:main-range}
2^{-J(s_1-s_2)}
\lesssim
e_{\lceil C_0 2^{Jd}\rceil}(\operatorname{id}_{\mathcal N})
\lesssim
2^{-J(s_1-s_2)}
+\|(W_j)_{j>J}\|_{\ell_{q_*}},
\end{equation}
where $W_j$ and $q_*$ are given by
\eqref{eq:Wj} and \eqref{eq:qstar}, respectively.
\end{theorem}

\begin{proof}
\textit{Step 1: Upper estimate.}
We first consider the corresponding compact
sequence space embedding on the unit cube $Q_{0,0}$,
\begin{equation*}
\operatorname{id}_n:
n^{s_1}_{\varphi_1,p_1,q_1}(Q_{0,0})
\hookrightarrow
n^{s_2}_{\varphi_2,p_2,q_2}(Q_{0,0}).
\end{equation*}
By \eqref{eq:seq}, the mappings
\[
U_i:
n^{s_i}_{\varphi_i,p_i,q_i}(Q_{0,0})
\to
\ell_{q_i}(E_{\varphi_i,p_i}^{(j)}),
\qquad
(\lambda_j)_j\mapsto(2^{js_i}\lambda_j)_j,
\quad i=1,2,
\]
are isometric isomorphisms. Hence
$e_k(\operatorname{id}_n)=e_k(T)$,
$k\in\mathbb N$, where
\[
T=U_2\circ\operatorname{id}_n\circ U_1^{-1}
=\operatorname{diag}(T_j),
\qquad
T_j=2^{-j(s_1-s_2)}\operatorname{id}_{E,j}.
\]
By Proposition~\ref{prop:physical},
\begin{equation}\label{eq:weighted-block}
e_k(T_j)
=2^{-j(s_1-s_2)}e_k(\operatorname{id}_{E,j})
\sim 2^{-j(s_1-s_2)}2^{-\frac{k}{2^{jd+1}}},
\qquad k\ge2^{jd+1}.
\end{equation}

Choose $M>\max\{2,2(s_1-s_2)\}$. For $J\in\mathbb N_0$, put
$k_j=\left\lceil M(J-j+1)2^{jd}\right\rceil$, $0\le j\le J$.
Then $k_j\ge2^{jd+1}$, and
\[
\sum_{j=0}^J k_j
\lesssim
\sum_{j=0}^J(J-j+1)2^{jd}=
2^{Jd}\sum_{\nu=0}^J(\nu+1)2^{-\nu d}\lesssim 2^{Jd}.
\]
Furthermore, it follows from \eqref{eq:weighted-block} that
\[
e_{k_j}(T_j)\lesssim
2^{-j(s_1-s_2)}2^{-\frac{k_j}{2^{jd+1}}}\le
2^{-j(s_1-s_2)}2^{-\frac M2(J-j+1)}\lesssim
2^{-J(s_1-s_2)}
2^{-(\frac M2-(s_1-s_2))(J-j)}.
\]
Since $M/2-(s_1-s_2)>0$, we obtain
\[
\|(e_{k_j}(T_j))_{j=0}^J\|_{\ell_{q_2}}
\lesssim 2^{-J(s_1-s_2)},
\]
with the usual modification if $q_2=\infty$.

On the other hand, Proposition~\ref{prop:block-norm}
and \eqref{eq:Wj} yield
$\|T_j\|\sim W_j$.
Consequently,
\[
\|(\|T_j\|)_{j>J}\|_{\ell_{q_*}}
\sim \|(W_j)_{j>J}\|_{\ell_{q_*}}.
\]
Applying Lemma~\ref{lem:allocation} with
$F=\{0,\ldots,J\}$, we obtain
\[
e_{\lceil C_1 2^{Jd}\rceil}
(\operatorname{id}_n)
\lesssim
2^{-J(s_1-s_2)}+\|(W_j)_{j>J}\|_{\ell_{q_*}}
\]
for some constant $C_1>0$.
By Lemma~\ref{lem:localization}, the desired upper estimate
follows with a fixed $C_0\ge A(C_1+1)$, where $A$ is the
integer in Lemma~\ref{lem:localization}.

\textit{Step 2: Lower estimate.}
By \eqref{eq:diagonal-lower}, 
\begin{equation}\label{eq:single-level-lower}
e_k(T_J)\le e_k(T)=e_k(\operatorname{id}_n)
\lesssim e_k(\operatorname{id}_{\mathcal N}),
\qquad k\in\mathbb N.
\end{equation}
Taking $k=\lceil C_0 2^{Jd}\rceil$ and using the lower estimate
in Proposition~\ref{prop:physical}, we obtain
\[
e_k(\operatorname{id}_{\mathcal N})\gtrsim
2^{-J(s_1-s_2)}2^{-k/2^{Jd+1}}\gtrsim2^{-J(s_1-s_2)},
\]
where the constants are independent of $J$.
\end{proof}

The following is an immediate consequence of Theorem~\ref{thm:global}.

\begin{corollary}\label{cor:range}
Let $s_i\in\mathbb R$, $0<p_i<\infty$,
$0<q_i\le\infty$ and $\varphi_i\in\mathcal G_{p_i}$,
$i=1,2$. Assume that $s_1>s_2$ and
\[
W_j\lesssim 2^{-j(s_1-s_2)},\qquad j\in\mathbb N_0,
\]
where $W_j$ is given by \eqref{eq:Wj}.
Then the embedding \eqref{eq:main-embedding}
is compact and
\begin{equation}\label{eq:sharp}
e_k(\operatorname{id}_{\mathcal N})
\sim k^{-(s_1-s_2)/d},
\qquad k\in\mathbb N.
\end{equation}
\end{corollary}

\begin{remark}\label{rem:range}

Let $\varphi_i(t)=t^{d/u_i}$, $t>0$, with
$0<p_i\le u_i<\infty$, $i=1,2$.
Then \eqref{eq:Wj} reads
\begin{align*}
W_j&=2^{-j(s_1-s_2)}2^{jd(1-\rho)/u_1}
\sup_{0\le\nu\le j}
2^{\nu d(\rho/u_1-1/u_2)}\\
&=2^{-j(s_1-s_2-\gamma)},
\end{align*}
where
\[
\gamma=d\max\left\{
0,\frac1{u_1}-\frac1{u_2},
\frac{p_1}{u_1}
\left(\frac1{p_1}-\frac1{p_2}\right)
\right\}.
\]
Thus the embedding \eqref{eq:main-embedding}
is compact if and only if $s_1-s_2>\gamma$,
which coincides with \cite[Theorem~2.10]{HS20}.
If $\gamma=0$, Corollary~\ref{cor:range}
recovers \cite[Theorem~4.2(i)]{HS20}
for Besov--Morrey spaces.
If $0<\gamma<s_1-s_2$, Theorem~\ref{thm:global}
yields
\[
k^{-(s_1-s_2)/d}
\lesssim e_k(\operatorname{id}_{\mathcal N})
\lesssim k^{-(s_1-s_2-\gamma)/d},
\qquad k\in\mathbb N.
\]
In Section~\ref{sec:sparse}, we obtain sharper
estimates under additional assumptions when
$p_1<p_2$.
\end{remark}

Compactness of the embedding \eqref{eq:main-embedding}
does not, in general, imply \eqref{eq:sharp},
even if $p_1\ge p_2$. We show it in the next example.

\begin{example}\label{ex:limiting-p-order}
Let $0<p_2\le p_1<\infty$, $0<q_1\le q_2\le\infty$
and
\[
0<s_1-s_2<\frac d{p_1},
\qquad
0<b<\min\left\{s_1-s_2,\frac{s_1-s_2}d\right\}.
\]
Let $\varphi_1(t)=t^{d/p_1}$, $t>0$, and
\[
\varphi_2(t)=
\begin{cases}
t^{d/p_1-(s_1-s_2)}(1+\log(1/t))^{-b},&0<t\le1,\\
t^{d/p_1-(s_1-s_2)},&t>1.
\end{cases}
\]
Clearly, $\varphi_1\in\mathcal G_{p_1}$. For $0<t<1$,
the logarithmic derivative of $\varphi_2$ is
$d/p_1-(s_1-s_2)+b/(1+\log(1/t))\in[0,d/p_1]$, since $b<s_1-s_2$.
For $t>1$ it equals $d/p_1-(s_1-s_2)$. Hence
$\varphi_2\in\mathcal G_{p_1}\subset\mathcal G_{p_2}$.
Since $\rho=1$ and $\varphi_2(t)/\varphi_1(t)$ is non-increasing
on $(0,1]$ (its logarithmic derivative is
$-(s_1-s_2)+b/(1+\log(1/t))<0$), the supremum in \eqref{eq:Wj}
is attained at $\nu=j$. Thus
\[
W_j=(1+j\log 2)^{-b}.
\]
Hence the embedding \eqref{eq:main-embedding}
is compact by \cite[Theorem~4.1]{HMS26}.

For $j\ge1$, consider the $2^{jd}$ sequences
$\varphi_1(2^{-j})^{-1}e_m$, where $e_m$ denotes
the unit vector corresponding to
$Q_{j,m}\subset Q_{0,0}$.
It follows from \eqref{eq:block} and \eqref{eq:Gp} that
\[
\|\varphi_1(2^{-j})^{-1}e_m\|_{E_{\varphi_1,p_1}^{(j)}}=1
\]
and, for $m\ne n$,
\[
\|\varphi_1(2^{-j})^{-1}(e_m-e_n)\|_{E_{\varphi_2,p_2}^{(j)}}
\ge
\frac{\varphi_2(2^{-j})}{\varphi_1(2^{-j})}.
\]
Consequently,
\[
e_{jd}(\operatorname{id}_{E,j})
\gtrsim
\frac{\varphi_2(2^{-j})}{\varphi_1(2^{-j})}.
\]
By \eqref{eq:single-level-lower}, we obtain
\[
e_{jd}(\operatorname{id}_{\mathcal N})
\gtrsim
2^{-j(s_1-s_2)}
\frac{\varphi_2(2^{-j})}{\varphi_1(2^{-j})}
=(1+j\log 2)^{-b}.
\]
Taking $j=\lceil k/d\rceil$ and using the
monotonicity of entropy numbers, we arrive at
\[
e_k(\operatorname{id}_{\mathcal N})
\gtrsim k^{-b},\qquad k\in\mathbb N.
\]
Since $b<(s_1-s_2)/d$, \eqref{eq:sharp} cannot hold.
\end{example}

We next establish a lower estimate for the entropy numbers
of the finite-dimensional embeddings, which will also be used
in Section~\ref{sec:sparse}.

\begin{proposition}\label{prop:sparse-lower}
Let $0<p_i<\infty$, $\varphi_i\in\mathcal G_{p_i}$,
$i=1,2$, and $j\in\mathbb N_0$. Let
\begin{equation}\label{eq:vj}
v_j=2^{jd}\varphi_1(2^{-j})^{p_1},\qquad
V_j=v_j\left(1+\log\frac1{\varphi_1(2^{-j})}\right).
\end{equation}
Then there exists $c>0$ such that
\begin{equation}\label{eq:sparse-lower-block}
e_k(\operatorname{id}_{E,j})\gtrsim
\max\left\{
\varphi_1(2^{-j})^{p_1/p_2-1},
\frac{\varphi_2(2^{-j})}{\varphi_1(2^{-j})}
\right\},
\qquad 1\le k\le cV_j,
\end{equation}
with constants independent of $j$ and $k$.
\end{proposition}

\begin{proof}
\textit{Step 1: Construction of sequences.}
We use a modification of the construction in the
proof of \cite[Proposition~4.2]{HS25}.
Let $N=2^{jd}$ and
\[
\ell=\left\lfloor\frac{\log v_j}{d\log 2}\right\rfloor,
\qquad n=2^{\ell d}.
\]
By \eqref{eq:Gp}, $1\le v_j\le N$, and hence
$0\le\ell\le j$ and $2^{-d}v_j<n\le v_j$.

The unit cube $Q_{0,0}$ contains $n$ level-$\ell$
dyadic subcubes, each of which contains $N/n$
level-$j$ dyadic cubes.
In each level-$\ell$ subcube, we select one
level-$j$ cube and assign its coefficient
one of the values $\pm\varphi_1(2^{-j})^{-1}$, $\pm\mathrm i\varphi_1(2^{-j})^{-1}$.
All remaining coefficients are set equal to zero.
In this way, we obtain sequences with exactly
$n$ nonzero coefficients.

\textit{Step 2: Estimate of the source quasi-norm.}
We show that every sequence $z$ constructed in
Step~1 belongs to the unit ball of
$E_{\varphi_1,p_1}^{(j)}$.

If $0\le\nu\le\ell$, then each level-$\nu$
subcube of $Q_{0,0}$ contains exactly
$2^{(\ell-\nu)d}$ nonzero coefficients.
Consequently,
\[
\varphi_1(2^{-\nu})2^{(\nu-j)d/p_1}
\left(
\sum_{Q_{j,m}\subset Q_{\nu,k}}
|z_{j,m}|^{p_1}
\right)^{1/p_1}
=
\frac{\varphi_1(2^{-\nu})}{\varphi_1(2^{-j})}
2^{(\ell-j)d/p_1}
\le
\frac{(n/N)^{1/p_1}}{\varphi_1(2^{-j})}
\le1,
\]
since $\varphi_1(2^{-\nu})\le1$ and $n\le v_j$.

If $\ell<\nu\le j$, then each level-$\nu$
subcube contains at most one nonzero coefficient.
By \eqref{eq:Gp},
\[
\varphi_1(2^{-\nu})2^{(\nu-j)d/p_1}
\left(\sum_{Q_{j,m}\subset Q_{\nu,k}}
|z_{j,m}|^{p_1}
\right)^{1/p_1}
\le
\frac{\varphi_1(2^{-\nu})}{\varphi_1(2^{-j})}
2^{-(j-\nu)d/p_1}
\le1.
\]
Thus, by \eqref{eq:block},
\[
\|z\|_{E_{\varphi_1,p_1}^{(j)}}\le1.
\]

\textit{Step 3: Selection of sequences.}
We use an elementary combinatorial argument;
cf.\ \cite[Remark~12]{MU21}.

In each level-$\ell$ subcube, there are $N/n$
possible locations and four possible values
for the nonzero coefficient. Thus the construction
in Step~1 yields $D^n$ distinct sequences, where
$D=4N/n\ge4$.

For any fixed sequence in this collection, there are
$\binom nh(D-1)^h$ sequences differing from it
in exactly $h$ level-$\ell$ subcubes.
Hence the number of sequences differing from it
in at most $\lfloor n/4\rfloor$ such subcubes
does not exceed
\[
\sum_{h=0}^{\lfloor n/4\rfloor}
\binom nh(D-1)^h
\le 2^nD^{n/4}\le D^{3n/4}.
\]

We select one sequence and remove all sequences
differing from it in at most $\lfloor n/4\rfloor$
level-$\ell$ subcubes.
Repeating this procedure, we obtain at least $\frac{D^n}{D^{3n/4}}=D^{n/4}$
sequences such that any two of them differ
in more than $n/4$ level-$\ell$ subcubes.

\textit{Step 4: Lower estimate.}
Consider two distinct sequences $z$ and $y$
selected in Step~3.
In each level-$\ell$ subcube in which they differ,
either the locations or the values of their
nonzero coefficients are different.
In both cases, at least one coefficient of $z-y$
has magnitude not less than
$\varphi_1(2^{-j})^{-1}$.
Consequently, there are at least $n/4$ such
coefficients.

Taking $\nu=0$ and $\nu=j$, respectively,
in \eqref{eq:block}, we obtain
\begin{align*}
\|z-y\|_{E_{\varphi_2,p_2}^{(j)}}
&\gtrsim
\max\left\{
\frac{(n/N)^{1/p_2}}{\varphi_1(2^{-j})},
\frac{\varphi_2(2^{-j})}{\varphi_1(2^{-j})}
\right\}\\
&\sim
\max\left\{
\varphi_1(2^{-j})^{p_1/p_2-1},
\frac{\varphi_2(2^{-j})}{\varphi_1(2^{-j})}
\right\},
\end{align*}
since $n\sim N\varphi_1(2^{-j})^{p_1}$.

Moreover, 
\[
n\log D
\sim v_j\left(1+\log\frac1{\varphi_1(2^{-j})}\right)
=V_j.
\]
Thus the unit ball of $E_{\varphi_1,p_1}^{(j)}$
contains at least $\exp(c_1V_j)$ sequences,
for some $c_1>0$, with the above pairwise
separation in the target quasi-norm.

The quasi-triangle constant of $E_{\varphi_2,p_2}^{(j)}$
is bounded independently of $j$ by \eqref{eq:block}.
Thus a ball of radius smaller than a fixed multiple of the
above separation cannot contain two of these sequences.
Since $2^{k-1}<\exp(c_1V_j)$ for
$1\le k\le cV_j$ with sufficiently small $c>0$,
the definition of entropy numbers yields
\eqref{eq:sparse-lower-block}.
\end{proof}

The logarithmic factor in $V_j$ in \eqref{eq:vj} reflects
the possible locations of the nonzero coefficients in the
above construction.

\begin{remark}\label{rem:sparse-lower}
Assume that the embedding \eqref{eq:main-embedding}
is compact and $V_j\to \infty$.
By \eqref{eq:single-level-lower}, we obtain
\[
2^{-j(s_1-s_2)}e_k(\operatorname{id}_{E,j})
\le e_k(\operatorname{id}_n)
\lesssim e_k(\operatorname{id}_{\mathcal N}),
\qquad k\in\mathbb N.
\]
Hence Proposition~\ref{prop:sparse-lower} yields
\[
e_{\lfloor cV_j\rfloor}(\operatorname{id}_{\mathcal N})
\gtrsim 2^{-j(s_1-s_2)}
\max\left\{
\varphi_1(2^{-j})^{p_1/p_2-1},
\frac{\varphi_2(2^{-j})}{\varphi_1(2^{-j})}
\right\}
\]
for some $c>0$ and all sufficiently large $j$.
\end{remark}

The following example shows that \eqref{eq:sharp}
may fail even if $p_1=p_2$ and $(W_j)_j$
decays exponentially.

\begin{example}\label{ex:strict-p-order}
Let $d=1$, $p_1=p_2=1$, $0<q_i\le\infty$,
$i=1,2$, $\varphi_1(t)=t^{1/2}$,
$\varphi_2(t)=1$, $t>0$, and $s_1-s_2=3/4$.
Then $W_j=2^{-j/4}$.
Hence the embedding \eqref{eq:main-embedding}
is compact. Moreover,
\begin{equation}\label{eq:strict-p-order}
e_k(\operatorname{id}_{\mathcal N})
\sim k^{-1/2}(\log(e+k))^{1/2},
\qquad k\in\mathbb N.
\end{equation}

Indeed, $V_j\sim 2^{j/2}(1+j)$, and
Remark~\ref{rem:sparse-lower} yields
\[
e_{\lfloor cV_j\rfloor}(\operatorname{id}_{\mathcal N})
\gtrsim 2^{-j/4}
\]
for some $c>0$ and all sufficiently large $j$.
By monotonicity, we obtain the lower estimate
in \eqref{eq:strict-p-order}.

As for the upper estimate, note that
$E_{\varphi_2,1}^{(j)}=\ell_\infty^{2^j}$
with equal norms and
\[
\|\operatorname{id}:
E_{\varphi_1,1}^{(j)}
\hookrightarrow \ell_1^{2^j}\|=2^j.
\]
Hence, by Lemma~\ref{lem:Schuett} and the ideal
property \eqref{eq:entropy-ideal},
\[
e_k(T_j)\lesssim
2^{j/4}\frac{1+j}{k},
\qquad k\in\mathbb N,
\]
where $T_j=2^{-3j/4}\operatorname{id}_{E,j}$.
For $k<\log(2^{j+1})$, the same estimate follows from
$e_k(T_j)\le\|T_j\|=2^{-j/4}$; for $k\ge2^{j+1}$,
it follows from the exponential estimate in
\eqref{eq:finite-lp-large}.

For $0\le j\le J$, we choose
\[
k_j=\left\lceil V_J2^{-(J-j)/8}\right\rceil.
\]
Then $\sum_{j=0}^Jk_j\lesssim V_J$ and
\[
e_{k_j}(T_j)
\lesssim 2^{-J/4}2^{-(J-j)/8}.
\]
On the other hand, since $\|T_j\|=2^{-j/4}$,
we have
\[
\|(\|T_j\|)_{j>J}\|_{\ell_{q_*}}
\lesssim 2^{-J/4}.
\]
Applying Lemmas~\ref{lem:allocation}
and~\ref{lem:localization}, we obtain
\[
e_{\lceil CV_J\rceil}(\operatorname{id}_{\mathcal N})
\lesssim 2^{-J/4}
\]
for some $C>0$.
Since $V_J\sim 2^{J/2}(1+J)$, the upper estimate
in \eqref{eq:strict-p-order} follows by monotonicity.

Thus \eqref{eq:sharp} does not hold, although
$p_1=p_2$ and $(W_j)_j$ decays exponentially.
\end{example}

%======================================================
\section{Improved estimates for entropy numbers when \texorpdfstring{$p_1<p_2$}{p1 < p2}}\label{sec:sparse}
%======================================================

The upper estimate in Theorem~\ref{thm:global} uses the
entropy numbers for large indices at the first few levels and
the operator norms at the remaining levels. We now obtain
more precise results for $p_1<p_2$ under a suitable relation
between the Morrey functions.

The lower estimates in Proposition~\ref{prop:sparse-lower}
apply without a relation between the Morrey functions.
To obtain corresponding upper estimates, we impose
the following condition.

\begin{proposition}\label{prop:schuett-block}
Let $0<p_1<p_2<\infty$ and
$\varphi_i\in\mathcal G_{p_i}$, $i=1,2$.
Assume that
\begin{equation}\label{eq:dominate}
\sup_{0<t\le1}
\frac{\varphi_2(t)}{\varphi_1(t)^{p_1/p_2}}<\infty.
\end{equation}
Then
\begin{equation}\label{eq:intermediate}
e_k(\operatorname{id}_{E,j})
\lesssim
\left(\frac{2^{jd}}k
\log\left(1+\frac{2^{jd}}k\right)\right)^{1/p_1-1/p_2},
\qquad k\ge\log(2^{jd+1}),\quad j\in\mathbb N_0,
\end{equation}
with an implicit constant independent of $j$ and $k$.
\end{proposition}

\begin{proof}
We put $N=2^{jd}$ and $\rho=p_1/p_2$.

\textit{Step 1.}
Since $|z_m|^{p_2}
\le\|z\|_{\ell_\infty^N}^{p_2-p_1}|z_m|^{p_1}$,
for any $z\in\mathbb C^N$ and any
$Q_{\nu,l}\subset Q_{0,0}$, $0\le\nu\le j$, we have
\[
\left(
2^{-(j-\nu)d}
\sum_{Q_{j,m}\subset Q_{\nu,l}}|z_m|^{p_2}
\right)^{1/p_2}
\le
\|z\|_{\ell_\infty^N}^{1-\rho}
\left(
2^{-(j-\nu)d}
\sum_{Q_{j,m}\subset Q_{\nu,l}}|z_m|^{p_1}
\right)^{1/p_2}.
\]
Multiplying both sides by $\varphi_2(2^{-\nu})$
and using \eqref{eq:dominate}, we obtain
\begin{align*}
&\varphi_2(2^{-\nu})
\left(
2^{-(j-\nu)d}
\sum_{Q_{j,m}\subset Q_{\nu,l}}|z_m|^{p_2}
\right)^{1/p_2}\\
&\qquad\lesssim
\|z\|_{\ell_\infty^N}^{1-\rho}
\left[
\varphi_1(2^{-\nu})
\left(
2^{-(j-\nu)d}
\sum_{Q_{j,m}\subset Q_{\nu,l}}|z_m|^{p_1}
\right)^{1/p_1}
\right]^\rho.
\end{align*}
Taking the supremum over all such cubes gives
\begin{equation}\label{eq:interp-block}
\|z\|_{E_{\varphi_2,p_2}^{(j)}}
\lesssim
\|z\|_{E_{\varphi_1,p_1}^{(j)}}^\rho
\|z\|_{\ell_\infty^N}^{1-\rho}.
\end{equation}

\textit{Step 2.}
Taking $\nu=0$ in \eqref{eq:block} and recalling
that $\varphi_1(1)=1$, we obtain
\begin{equation}\label{eq:source-lp-est}
\|z\|_{\ell_{p_1}^N}
\le N^{1/p_1}\|z\|_{E_{\varphi_1,p_1}^{(j)}}.
\end{equation}
Using the factorization
\[
E_{\varphi_1,p_1}^{(j)}
\hookrightarrow \ell_{p_1}^N
\hookrightarrow \ell_\infty^N,
\]
we obtain by \eqref{eq:entropy-ideal} and
\eqref{eq:finite-lp-middle} that
\begin{align}
e_k(\operatorname{id}:
E_{\varphi_1,p_1}^{(j)}
\hookrightarrow \ell_\infty^N)
&\le N^{1/p_1}
e_k(\operatorname{id}:
\ell_{p_1}^N\hookrightarrow \ell_\infty^N)
\notag\\
&\lesssim
\left(\frac Nk\log\left(1+\frac Nk\right)\right)^{1/p_1},
\label{eq:source-linfty-entropy}
\end{align}
for $\log(2N)\le k\le2N$.
If $k\ge2N$, it follows from
\eqref{eq:finite-lp-large} that
\[
e_k(\operatorname{id}:
E_{\varphi_1,p_1}^{(j)}
\hookrightarrow \ell_\infty^N)
\lesssim 2^{-k/(2N)}
\lesssim
\left(\frac Nk\log\left(1+\frac Nk\right)\right)^{1/p_1}.
\]
Thus \eqref{eq:source-linfty-entropy} holds
for all $k\ge\log(2N)$.

\textit{Step 3. }
Let $B$ be the unit ball of $E_{\varphi_1,p_1}^{(j)}$.
For $\varepsilon>
e_k(\operatorname{id}:
E_{\varphi_1,p_1}^{(j)}
\hookrightarrow \ell_\infty^N)$,
there exist $y_l\in\ell_\infty^N$,
$l=1,\ldots,2^{k-1}$, such that
\[
B\subset
\bigcup_{l=1}^{2^{k-1}}
(y_l+\varepsilon B_{\ell_\infty^N}).
\]
For each nonempty intersection
$B\cap(y_l+\varepsilon B_{\ell_\infty^N})$,
we choose a point $w_l$ in this intersection.
For any $z$ in the same intersection, we have
\[
\|z-w_l\|_{\ell_\infty^N}\le2\varepsilon
\quad\text{and}\quad
\|z-w_l\|_{E_{\varphi_1,p_1}^{(j)}}\lesssim1,
\]
by the triangle inequality in $\ell_\infty^N$
and the uniform quasi-triangle inequality in
$E_{\varphi_1,p_1}^{(j)}$, respectively.
It follows from \eqref{eq:interp-block} that
\[
\|z-w_l\|_{E_{\varphi_2,p_2}^{(j)}}
\lesssim\varepsilon^{1-\rho}.
\]
Consequently, $B$ can be covered by at most
$2^{k-1}$ balls in $E_{\varphi_2,p_2}^{(j)}$
of radius $C\varepsilon^{1-\rho}$.
Since $\varepsilon$ can be chosen arbitrarily close to
$e_k(\operatorname{id}:E_{\varphi_1,p_1}^{(j)}
\hookrightarrow \ell_\infty^N)$, we obtain
\[
e_k(\operatorname{id}_{E,j})
\lesssim
\left[
e_k(\operatorname{id}:
E_{\varphi_1,p_1}^{(j)}
\hookrightarrow \ell_\infty^N)
\right]^{1-\rho}.
\]
Together with \eqref{eq:source-linfty-entropy}, this yields \eqref{eq:intermediate}.
\end{proof}

To present the main results in this section, we need
to control the behavior of $\varphi_1$ in
\eqref{eq:main-embedding} on $(0,1]$.
For this purpose, inspired by \cite{HLMS25}, we introduce the following quantity.
Let $0<p<\infty$ and $\varphi\in\mathcal G_p$. Put
\begin{equation}\label{eq:upper-growth}
\kappa_\varphi:=
\inf\left\{
\sigma\ge0: \varphi(2^{-J})\lesssim 2^{K\sigma}\varphi(2^{-(J+K)}),\quad J,K\in\mathbb N_0
\right\},
\end{equation}
where the implicit constant is independent of $J$ and $K$.
It follows from \eqref{eq:Gp} that $0\le\kappa_\varphi\le d/p$.
In particular, if $\varphi(t)=t^{d/u}$ for $t>0$ and
$0<p\le u<\infty$, then $\kappa_\varphi=d/u$.
Moreover, $\kappa_\varphi=\kappa_\psi$ whenever
$\varphi,\psi\in\mathcal G_p$ and $\varphi(t)\sim\psi(t)$
for $0<t\le1$, since the equivalence constants can be absorbed
in the implicit constant in \eqref{eq:upper-growth}.
For every $\sigma>\kappa_\varphi$, there
exists a positive constant $C_\sigma$ such that
\begin{equation}\label{eq:kappa-est}
\varphi(2^{-J})\le
C_\sigma 2^{K\sigma}\varphi(2^{-(J+K)}),
\qquad J,K\in\mathbb N_0.
\end{equation}

For $0<p_1<p_2<\infty$, we introduce a simpler expression
for $W_j$ in \eqref{eq:Wj}, which is useful under assumption
\eqref{eq:dominate}. For $j\in\mathbb N_0$, put
\begin{equation}\label{eq:Wj-star}
W_j^*=2^{-j(s_1-s_2)}
\varphi_1(2^{-j})^{p_1/p_2-1},
\end{equation}
and recall that
$T_j=2^{-j(s_1-s_2)}\operatorname{id}_{E,j}$.
The following lemma will be used in the proofs of
the main results of this section.

\begin{lemma}\label{lem:Wj-star}
Let $0<p_1<p_2<\infty$, $s_i\in\mathbb R$,
$0<q_i\le\infty$ and $\varphi_i\in\mathcal G_{p_i}$,
$i=1,2$.
\begin{itemize}
\item[\rm(i)] If \eqref{eq:dominate} holds, then for $j\in\mathbb N_0$,
\begin{equation}\label{eq:W-h-comparison}
\|T_j\|\sim W_j\sim W_j^*.
\end{equation}

\item[\rm(ii)] For every $\sigma>\kappa_{\varphi_1}$,
we have
\begin{equation}\label{eq:geometric-h-star}
W_{J+K}^*
\lesssim
2^{-K(s_1-s_2-(1-p_1/p_2)\sigma)}W_J^*,
\qquad J,K\in\mathbb N_0.
\end{equation}
The implicit constant may depend on $\sigma$ but not on $J$ or $K$.

\item[\rm(iii)] If \eqref{eq:dominate} holds and
\[
s_1-s_2>
\left(1-\frac{p_1}{p_2}\right)\kappa_{\varphi_1},
\]
then the embedding \eqref{eq:main-embedding}
is compact and
\begin{equation}\label{eq:sparse-tail}
\|(\|T_j\|)_{j>J}\|_{\ell_{q_*}}
\lesssim W_J^*,
\qquad J\in\mathbb N_0,
\end{equation}
where $q_*$ is given by \eqref{eq:qstar}.
\end{itemize}
\end{lemma}

\begin{proof}
Under \eqref{eq:dominate}, the normalization
$\varphi_1(1)=\varphi_2(1)=1$ gives
\[
1\le\sup_{0\le\nu\le j}\frac{\varphi_2(2^{-\nu})}{\varphi_1(2^{-\nu})^{p_1/p_2}}\lesssim1.
\]
Hence (i) follows from \eqref{eq:Wj}, \eqref{eq:Wj-star} and
Proposition~\ref{prop:block-norm}.

To prove (ii), let $\sigma>\kappa_{\varphi_1}$. Then \eqref{eq:kappa-est} gives
\[
W_{J+K}^*=
2^{-K(s_1-s_2)}
\left(
\frac{\varphi_1(2^{-J})}
{\varphi_1(2^{-(J+K)})}
\right)^{1-p_1/p_2}W_J^*
\lesssim
2^{-K(s_1-s_2-(1-p_1/p_2)\sigma)}W_J^*.
\]
This proves \eqref{eq:geometric-h-star}.

Finally, under the assumption in (iii), we can choose
$\sigma>\kappa_{\varphi_1}$ such that
$s_1-s_2>(1-p_1/p_2)\sigma$.
It follows from (i) and (ii) that
$(W_j)_{j\in\mathbb N_0}\in\ell_{q_*}$
and $W_j\to 0$ as $j\to \infty$.
Hence the embedding \eqref{eq:main-embedding}
is compact by \cite[Theorem~4.1]{HMS26}.
Furthermore,
\begin{align*}
\|(\|T_j\|)_{j>J}\|_{\ell_{q_*}}
&\lesssim
\|(W_{J+K}^*)_{K\in\mathbb N}\|_{\ell_{q_*}}\\
&\lesssim
W_J^*
\left\|
\left(
2^{-K(s_1-s_2-(1-p_1/p_2)\sigma)}
\right)_{K\in\mathbb N}
\right\|_{\ell_{q_*}}\lesssim W_J^*,
\end{align*}
which proves (iii).
\end{proof}

We now present the main results of this section by
distinguishing three cases according to whether
$s_1-s_2$ is greater than, equal to, or less than
$d(1/p_1-1/p_2)$.

\begin{theorem}\label{thm:large-smoothness}
Let $0<p_1<p_2<\infty$, $s_i\in\mathbb R$,
$0<q_i\le\infty$ and $\varphi_i\in\mathcal G_{p_i}$,
$i=1,2$. Assume \eqref{eq:dominate} and
\[
s_1-s_2>d\left(\frac1{p_1}-\frac1{p_2}\right).
\]
Then the embedding \eqref{eq:main-embedding}
is compact and
\begin{equation}\label{eq:large-smoothness}
e_k(\operatorname{id}_{\mathcal N})
\sim k^{-(s_1-s_2)/d},
\qquad k\in\mathbb N.
\end{equation}
\end{theorem}

\begin{proof}

Since $(1-p_1/p_2)\kappa_{\varphi_1}\le d(1/p_1-1/p_2)<s_1-s_2$,
compactness follows from Lemma~\ref{lem:Wj-star}.
The lower estimate in \eqref{eq:large-smoothness} follows from Theorem~\ref{thm:global} and the monotonicity of entropy numbers. It remains to show the upper estimate.

As in the proof of Theorem~\ref{thm:global},
we first consider $\operatorname{id}_n$ and identify its entropy numbers
with those of $T=\operatorname{diag}(T_j)$.
Since $\varphi_1(2^{-j})\ge 2^{-jd/p_1}$,
it follows from \eqref{eq:W-h-comparison} that
\[
\|T_j\|
\lesssim
2^{-j(s_1-s_2)}\varphi_1(2^{-j})^{p_1/p_2-1}
\le
2^{-j(s_1-s_2-d(1/p_1-1/p_2))},
\qquad j\in\mathbb N_0.
\]
For $J\in\mathbb N$, put
\[
J_1=
\left\lceil
\frac{J(s_1-s_2)}
{s_1-s_2-d(1/p_1-1/p_2)}
\right\rceil.
\]
We choose the entropy indices
\[
k_j=
\begin{cases}
\left\lceil
2(s_1-s_2+1)(J-j+1)2^{jd}
\right\rceil,
&0\le j\le J,\\[2mm]
\left\lceil
2^{Jd}
2^{-\frac{j-J}{2}
(\frac{s_1-s_2}{1/p_1-1/p_2}-d)}
\right\rceil,
&J<j\le J_1.
\end{cases}
\]
Then
\[
\sum_{j=0}^{J_1}k_j
\lesssim 2^{Jd} \sum_{l=0}^J(l+1)2^{-ld}
+2^{Jd} \sum_{l=1}^{J_1-J}2^{-\frac l2(\frac{s_1-s_2}{1/p_1-1/p_2}-d)}+J_1+1
\lesssim 2^{Jd}.
\]

For $0\le j\le J$, it follows from
\eqref{eq:weighted-block} that
\[
e_{k_j}(T_j)
\lesssim
2^{-j(s_1-s_2)}
2^{-(s_1-s_2+1)(J-j+1)}
\lesssim
2^{-J(s_1-s_2)}2^{-(J-j)}.
\]
Consequently,
\[
\|(e_{k_j}(T_j))_{j=0}^J\|_{\ell_{q_2}}
\lesssim 2^{-J(s_1-s_2)}.
\]

For $J<j\le J_1$, the choice of $J_1$ and $k_j$
gives
\[
k_j\ge
2^{Jd}
2^{-\frac{J_1-J}{2}
(\frac{s_1-s_2}{1/p_1-1/p_2}-d)}
\gtrsim 2^{Jd/2}.
\]
Hence $k_j\ge\log(2^{jd+1})$ for all
$J<j\le J_1$ and sufficiently large $J$.
Furthermore,
\[
\frac{2^{jd}}{k_j}
\le
2^{\frac{j-J}{2}
(d+\frac{s_1-s_2}{1/p_1-1/p_2})},
\qquad
\log\left(1+\frac{2^{jd}}{k_j}\right)
\lesssim 1+j-J.
\]
By Proposition~\ref{prop:schuett-block}, we obtain
\begin{align*}
e_{k_j}(T_j)
&\lesssim
2^{-j(s_1-s_2)}
\left(
\frac{2^{jd}}{k_j}
\log\left(1+\frac{2^{jd}}{k_j}\right)
\right)^{1/p_1-1/p_2}\\
&\lesssim
2^{-J(s_1-s_2)}
2^{-\frac{j-J}{2}
(s_1-s_2-d(1/p_1-1/p_2))}
(1+j-J)^{1/p_1-1/p_2}.
\end{align*}
Since $s_1-s_2>d(1/p_1-1/p_2)$, we obtain
\[
\|(e_{k_j}(T_j))_{j=J+1}^{J_1}\|_{\ell_{q_2}}
\lesssim 2^{-J(s_1-s_2)}.
\]

On the other hand, by the above estimate for $\|T_j\|$ and the choice of $J_1$,
\[
\|(\|T_j\|)_{j>J_1}\|_{\ell_{q_*}}
\lesssim
2^{-J_1(s_1-s_2-d(1/p_1-1/p_2))}
\le 2^{-J(s_1-s_2)}.
\]
Applying Lemma~\ref{lem:allocation}, we obtain
\[
e_{\lceil C2^{Jd}\rceil}(\operatorname{id}_n)
\lesssim 2^{-J(s_1-s_2)}
\]
for some $C>0$ and all sufficiently large $J$.
Together with Lemma~\ref{lem:localization}
and the monotonicity of entropy numbers,
this yields
\[
e_k(\operatorname{id}_{\mathcal N})
\lesssim k^{-(s_1-s_2)/d},
\qquad k\in\mathbb N.
\]
\end{proof}

\begin{remark}\label{rem:large-smoothness-classical}
For $\varphi_i(t)=t^{d/u_i}$, $0<p_i\le u_i<\infty$,
$i=1,2$, condition \eqref{eq:dominate} is equivalent to
$1/u_2\ge p_1/(u_1p_2)$.
In particular, Theorem~\ref{thm:large-smoothness}
recovers the corresponding Besov--Morrey result
in \cite[Theorem~4.4(i)]{HS20} under our assumptions
on $\Omega$.
\end{remark}

We next consider the limiting case.

\begin{theorem}\label{thm:endpoint}
Let $0<p_1<p_2<\infty$, $s_i\in\mathbb R$,
$0<q_i\le\infty$ and $\varphi_i\in\mathcal G_{p_i}$,
$i=1,2$. Assume \eqref{eq:dominate},
$\kappa_{\varphi_1}<d/p_1$ and
\[
s_1-s_2=d\left(\frac1{p_1}-\frac1{p_2}\right).
\]
Then the embedding \eqref{eq:main-embedding}
is compact and
\begin{equation}\label{eq:endpoint}
\begin{aligned}
k^{-(1/p_1-1/p_2)}
&\lesssim e_k(\operatorname{id}_{\mathcal N})\\
&\lesssim k^{-(1/p_1-1/p_2)}
(\log(e+k))^{2(1/p_1-1/p_2)+1/q_2},
\qquad k\in\mathbb N.
\end{aligned}
\end{equation}
\end{theorem}

\begin{proof}
Since $(1-p_1/p_2)\kappa_{\varphi_1}<s_1-s_2$, compactness follows from
Lemma~\ref{lem:Wj-star}. The lower estimate follows from
Theorem~\ref{thm:global} and the monotonicity of entropy numbers.
For the upper estimate, we argue as in the proof of
Theorem~\ref{thm:large-smoothness}.

Choose
$\kappa_{\varphi_1}<\sigma<d/p_1$ and, for
$J\in\mathbb N$, put
\[
J_1=
\left\lceil\frac{Jd}{d-p_1\sigma}\right\rceil.
\]
We choose the entropy indices
\[
k_j=
\begin{cases}
\left\lceil
2(s_1-s_2+1)(J-j+1)2^{jd}
\right\rceil,
&0\le j\le J,\\[2mm]
\left\lceil
\frac{2^{Jd}}{J+1}
\right\rceil,
&J<j\le J_1.
\end{cases}
\]
Since $J_1\lesssim J$, we obtain, as in the proof of
Theorem~\ref{thm:large-smoothness},
\[
\sum_{j=0}^{J_1}k_j\lesssim2^{Jd} \quad\text{and}\quad
\|(e_{k_j}(T_j))_{j=0}^J\|_{\ell_{q_2}}
\lesssim2^{-J(s_1-s_2)}.
\]

For $J<j\le J_1$ and sufficiently large $J$,
we have $k_j\ge\log(2^{jd+1})$ and
\[
\log\left(1+\frac{2^{jd}}{k_j}\right)
\le
\log\left(1+(J+1)2^{(j-J)d}\right)
\lesssim J+1.
\]
By Proposition~\ref{prop:schuett-block} and
the assumption on $s_1-s_2$, we obtain
\[
e_{k_j}(T_j)
\lesssim
\left(
\frac1{k_j}
\log\left(1+\frac{2^{jd}}{k_j}\right)
\right)^{1/p_1-1/p_2}
\lesssim
2^{-J(s_1-s_2)}
(J+1)^{2(1/p_1-1/p_2)}.
\]
Since $J_1-J\lesssim J$, it follows that
\[
\|(e_{k_j}(T_j))_{j=J+1}^{J_1}\|_{\ell_{q_2}}
\lesssim
2^{-J(s_1-s_2)}
(J+1)^{2(1/p_1-1/p_2)+1/q_2}.
\]
Moreover, by \eqref{eq:sparse-tail},
\eqref{eq:geometric-h-star} and the choice of $J_1$,
we have
\[
\|(\|T_j\|)_{j>J_1}\|_{\ell_{q_*}}
\lesssim W_{J_1}^*
\lesssim
2^{-J_1(1-p_1/p_2)(d/p_1-\sigma)}
\le2^{-J(s_1-s_2)}.
\]
Applying Lemma~\ref{lem:allocation} and
Lemma~\ref{lem:localization}, we obtain
\[
e_{\lceil C2^{Jd}\rceil}(\operatorname{id}_{\mathcal N})
\lesssim
2^{-J(s_1-s_2)}
(J+1)^{2(1/p_1-1/p_2)+1/q_2}
\]
for some $C>0$ and all sufficiently large $J$.
The upper estimate in \eqref{eq:endpoint}
follows by monotonicity.
\end{proof}

For the subsequent results, we establish
some properties of the sequences $(v_j)_{j\in\mathbb N_0}$
and $(V_j)_{j\in\mathbb N_0}$ given by \eqref{eq:vj}.
Assume that $\kappa_{\varphi_1}<d/p_1$ and choose
$\kappa_{\varphi_1}<\sigma<d/p_1$.
By \eqref{eq:kappa-est} and \eqref{eq:Gp}, we have
\begin{equation}\label{eq:v-ratio}
2^{K(d-p_1\sigma)}v_J
\lesssim v_{J+K}\le2^{Kd}v_J,
\qquad J,K\in\mathbb N_0.
\end{equation}
Moreover, writing
\[
L_j=1+\log\frac1{\varphi_1(2^{-j})},
\qquad j\in\mathbb N_0,
\]
we have $V_j=v_jL_j$.
It follows from \eqref{eq:Gp} that both $(v_j)_j$
and $(L_j)_j$ are non-decreasing and
$L_{j+1}\le L_j+\frac d{p_1}\log2$.
Consequently,
\begin{equation}\label{eq:V-growth}
V_{J+K}\gtrsim2^{K(d-p_1\sigma)}V_J,
\qquad J,K\in\mathbb N_0,
\end{equation}
and $V_j\le V_{j+1}\lesssim V_j$.
In particular, $V_j\to \infty$ as $j\to \infty$.
Note that these estimates hold independently of
condition \eqref{eq:dominate}.

\begin{remark}\label{rem:endpoint}
Under the assumptions of Theorem~\ref{thm:endpoint},
the lower estimate in Remark~\ref{rem:sparse-lower}
yields
\[
e_{\lfloor cV_J\rfloor}(\operatorname{id}_{\mathcal N})
\gtrsim
2^{-J(s_1-s_2)}
\varphi_1(2^{-J})^{p_1/p_2-1}
=v_J^{-(1/p_1-1/p_2)}
\]
for some $c>0$ and every sufficiently large $J$.
By \eqref{eq:V-growth}, we can choose a fixed integer
$l\ge1$ such that $\lceil V_J\rceil\le\lfloor cM_{J+l}\rfloor$
for all sufficiently large $J$.
Hence, by monotonicity and \eqref{eq:v-ratio},
\[
e_{\lceil V_J\rceil}(\operatorname{id}_{\mathcal N})
\ge
e_{\lfloor cM_{J+l}\rfloor}(\operatorname{id}_{\mathcal N})
\gtrsim v_{J+l}^{-(1/p_1-1/p_2)}
\gtrsim v_J^{-(1/p_1-1/p_2)}.
\]
In particular, if $\varphi_1(t)=t^{d/u_1}$,
$t>0$, with $p_1<u_1<\infty$, then
\[
v_J=2^{Jd(1-p_1/u_1)},
\qquad
V_J\sim v_J(1+J).
\]
Since $1+J\sim\log(e+V_J)$ and consecutive values
of $V_J$ are comparable, we obtain the stronger
lower estimate
\[
e_k(\operatorname{id}_{\mathcal N})
\gtrsim
k^{-(1/p_1-1/p_2)}
(\log(e+k))^{1/p_1-1/p_2},
\qquad k\in\mathbb N.
\]

This shows that the entropy number \eqref{eq:large-smoothness} in
Theorem~\ref{thm:large-smoothness} does not, in general, extend to the limiting case $s_1-s_2=d(1/p_1-1/p_2)$.
\end{remark}

Finally, we consider the case $s_1-s_2<d(1/p_1-1/p_2)$.

\begin{theorem}\label{thm:sparse-window}
Let $0<p_1<p_2<\infty$, $s_i\in\mathbb R$,
$0<q_i\le\infty$ and $\varphi_i\in\mathcal G_{p_i}$,
$i=1,2$. Assume $\kappa_{\varphi_1}<d/p_1$ and
\[
0<s_1-s_2<
d\left(\frac1{p_1}-\frac1{p_2}\right).
\]
Suppose that the embedding \eqref{eq:main-embedding}
is compact. Let $V_J$ be given by \eqref{eq:vj}
and $q_*$ by \eqref{eq:qstar}.

\begin{itemize}
\item[\rm(i)] If \eqref{eq:dominate} holds, then
\begin{equation}\label{eq:sparse-window-tail}
e_{\lceil V_J\rceil}(\operatorname{id}_{\mathcal N})
\sim
\left\|
\left(
2^{-j(s_1-s_2)}
\varphi_1(2^{-j})^{p_1/p_2-1}
\right)_{j\ge J}
\right\|_{\ell_{q_*}}
\end{equation}
for every sufficiently large $J$.

\item[\rm(ii)] The equivalence
\begin{equation}\label{eq:sparse-window}
e_{\lceil V_J\rceil}(\operatorname{id}_{\mathcal N})
\sim
2^{-J(s_1-s_2)}
\varphi_1(2^{-J})^{p_1/p_2-1}
\end{equation}
holds for every sufficiently large $J$ if and only if
\eqref{eq:dominate} holds and
\begin{equation}\label{eq:tail-condition}
\|(W_j^*)_{j\ge J}\|_{\ell_{q_*}}
\lesssim W_J^*,
\qquad J\in\mathbb N_0.
\end{equation}
\end{itemize}
The equivalence constants are independent of $J$.
\end{theorem}

\begin{proof}
\textit{Step 1}. We first prove (i). 
Again, as in the proof of Theorem~\ref{thm:global}, we consider
$\operatorname{id}_n$ and identify its entropy numbers with those of
$T=\operatorname{diag}(T_j)$.
By compactness, \cite[Theorem~4.1]{HMS26} and
\eqref{eq:W-h-comparison}, we have
$(W_j^*)_{j\in\mathbb N_0}\in\ell_{q_*}$, where $W_j^*$ is given by \eqref{eq:Wj-star}.

\textit{Step 1.1: The lower estimate.}
By Proposition~\ref{prop:sparse-lower}, there exists
a positive constant $c$ such that
\[
e_k(T_j)\gtrsim
2^{-j(s_1-s_2)}
\varphi_1(2^{-j})^{p_1/p_2-1}
=W_j^*,
\qquad 1\le k\le cV_j.
\]
Since $(V_j)_j$ is non-decreasing and $V_j\to \infty$,
we obtain
\[
e_{\lfloor cV_J\rfloor}(T_j)\gtrsim W_j^*,
\qquad j\ge J,
\]
for every sufficiently large $J$.
Applying \eqref{eq:diagonal-lower}, we have
\[
e_{\lfloor cV_J\rfloor}(\operatorname{id}_n)
=e_{\lfloor cV_J\rfloor}(T)
\ge
\|(e_{\lfloor cV_J\rfloor}(T_j))_{j\ge J}\|_{\ell_{q_*}}
\gtrsim\|(W_j^*)_{j\ge J}\|_{\ell_{q_*}}.
\]
Hence Lemma~\ref{lem:localization} yields
\begin{equation}\label{eq:sparse-tail-lower}
e_{\lfloor cV_J\rfloor}(\operatorname{id}_{\mathcal N})
\gtrsim
\|(W_j^*)_{j\ge J}\|_{\ell_{q_*}}.
\end{equation}

\textit{Step 1.2: The upper estimate.}
Choose $\kappa_{\varphi_1}<\sigma<d/p_1$ and
\[
0<\lambda<
\min\left\{
d-p_1\sigma,\,
d-\frac{s_1-s_2}{1/p_1-1/p_2}
\right\}.
\]
For $0\le j\le J$, put
\[
k_j=\left\lceil
V_J2^{-\lambda(J-j)}
\right\rceil.
\]
By \eqref{eq:V-growth}, we have
\begin{equation}\label{eq:budget-verified}
\sum_{j=0}^J k_j
\le
V_J\sum_{l=0}^J2^{-\lambda l}+J+1
\lesssim V_J.
\end{equation}
Furthermore,
\[
k_j\ge V_J2^{-\lambda J}
\gtrsim
2^{J(d-p_1\sigma-\lambda)}.
\]
Since $d-p_1\sigma-\lambda>0$, we have
$k_j\ge\log(2^{jd+1})$ for all $0\le j\le J$
and sufficiently large $J$.

By the choice of $k_j$, we obtain
\[
\frac{2^{jd}}{k_j}
\le
\varphi_1(2^{-J})^{-p_1}L_J^{-1}
2^{-(d-\lambda)(J-j)}.
\]
Since $L_J\ge1$ and $d-\lambda>0$, it follows that
\[
\log\left(1+\frac{2^{jd}}{k_j}\right)
\le
\log\left(1+\varphi_1(2^{-J})^{-p_1}\right)
\lesssim L_J.
\]
Consequently, Proposition~\ref{prop:schuett-block}
yields
\begin{align*}
e_{k_j}(T_j)
&\lesssim
2^{-j(s_1-s_2)}
\left(
\frac{2^{jd}}{k_j}
\log\left(1+\frac{2^{jd}}{k_j}\right)
\right)^{1/p_1-1/p_2}\\
&\lesssim
W_J^*
2^{-(J-j)((d-\lambda)(1/p_1-1/p_2)-(s_1-s_2))}.
\end{align*}
Since
$(d-\lambda)(1/p_1-1/p_2)>s_1-s_2$, we obtain
\[
\|(e_{k_j}(T_j))_{j=0}^J\|_{\ell_{q_2}}
\lesssim W_J^*.
\]
Moreover, by \eqref{eq:W-h-comparison},
\[
\|(\|T_j\|)_{j>J}\|_{\ell_{q_*}}
\sim\|(W_j^*)_{j>J}\|_{\ell_{q_*}}.
\]
Combining these estimates with
\eqref{eq:budget-verified} and applying
Lemmas~\ref{lem:allocation} and~\ref{lem:localization} , we have 
\begin{equation}\label{eq:sparse-tail-upper}
e_{\lceil CV_J\rceil}(\operatorname{id}_{\mathcal N})
\lesssim\|(W_j^*)_{j\ge J}\|_{\ell_{q_*}}.
\end{equation}
for some $C>0$.

\textit{Step 1.3: The equivalence in
\eqref{eq:sparse-window-tail}.}
By \eqref{eq:V-growth}, we can choose a fixed
integer $l\ge1$ such that
\[
\lceil CV_{J-l}\rceil
\le\lceil V_J\rceil
\le\lfloor cV_{J+l}\rfloor
\]
for every sufficiently large $J$.
Since $\varphi_1$ is non-decreasing, we have
\[
W_{j+l}^*\ge2^{-l(s_1-s_2)}W_j^*,
\qquad j\in\mathbb N_0.
\]
Consequently,
\[
\|(W_j^*)_{j\ge J+l}\|_{\ell_{q_*}}
\le
\|(W_j^*)_{j\ge J}\|_{\ell_{q_*}}
\le
2^{l(s_1-s_2)}
\|(W_j^*)_{j\ge J+l}\|_{\ell_{q_*}},
\]
which also gives
\[
\|(W_j^*)_{j\ge J-l}\|_{\ell_{q_*}}
\sim
\|(W_j^*)_{j\ge J}\|_{\ell_{q_*}}
\sim
\|(W_j^*)_{j\ge J+l}\|_{\ell_{q_*}}.
\]
Together with \eqref{eq:sparse-tail-lower},
\eqref{eq:sparse-tail-upper} and the monotonicity
of entropy numbers, this yields
\[
e_{\lceil V_J\rceil}(\operatorname{id}_{\mathcal N})
\sim\|(W_j^*)_{j\ge J}\|_{\ell_{q_*}},
\]
which proves \eqref{eq:sparse-window-tail}.

\textit{Step 2}. We next show (ii). 
If \eqref{eq:dominate} and \eqref{eq:tail-condition}
hold, then \eqref{eq:sparse-window} follows from {\rm(i)},
since $W_J^*\le\|(W_j^*)_{j\ge J}\|_{\ell_{q_*}}$.

Conversely, suppose that \eqref{eq:sparse-window}
holds. By Proposition~\ref{prop:sparse-lower} and
Lemma~\ref{lem:localization}, we obtain
\[
e_{\lfloor cV_J\rfloor}(\operatorname{id}_{\mathcal N})
\gtrsim W_J^*
\max\left\{
1,\frac{\varphi_2(2^{-J})}
{\varphi_1(2^{-J})^{p_1/p_2}}
\right\}
\]
for some $c>0$ and every sufficiently large $J$.
Since \eqref{eq:V-growth} holds independently of
\eqref{eq:dominate}, we can choose a fixed integer
$l\ge1$ such that $\lceil V_{J-l}\rceil\le\lfloor cV_J\rfloor$ 
for all sufficiently large $J$.
Hence, by monotonicity and \eqref{eq:sparse-window},
\[
e_{\lfloor cV_J\rfloor}(\operatorname{id}_{\mathcal N})
\le
e_{\lceil V_{J-l}\rceil}(\operatorname{id}_{\mathcal N})
\lesssim W_{J-l}^*\lesssim W_J^*.
\]
Combining these estimates, we obtain
\[
\sup_{J\in\mathbb N_0}
\frac{\varphi_2(2^{-J})}
{\varphi_1(2^{-J})^{p_1/p_2}}<\infty.
\]
Moreover, for $2^{-(J+1)}\le t\le2^{-J}$,
it follows from \eqref{eq:Gp} that
\[
\frac{\varphi_2(t)}{\varphi_1(t)^{p_1/p_2}}
\le
\frac{\varphi_2(2^{-J})}
{\varphi_1(2^{-(J+1)})^{p_1/p_2}}
\le
2^{d/p_2}
\frac{\varphi_2(2^{-J})}
{\varphi_1(2^{-J})^{p_1/p_2}}.
\]
Thus \eqref{eq:dominate} holds.
Consequently, {\rm(i)} applies, and comparing \eqref{eq:sparse-window}
with \eqref{eq:sparse-window-tail} yields
\eqref{eq:tail-condition} for all sufficiently large
$J$. By compactness, the remaining finitely many
indices can be included by increasing the implicit
constant.
\end{proof}

Since consecutive values of $V_J$ and the corresponding tail
quasi-norms are comparable, \eqref{eq:sparse-window-tail}
determines the entropy numbers up to equivalence for all
sufficiently large indices.

\begin{corollary}\label{cor:sharp-window}
Let $0<p_1<p_2<\infty$, $s_i\in\mathbb R$,
$0<q_i\le\infty$ and $\varphi_i\in\mathcal G_{p_i}$,
$i=1,2$. Assume \eqref{eq:dominate} and
\begin{equation}\label{eq:improved-directionB-condition}
\left(1-\frac{p_1}{p_2}\right)\kappa_{\varphi_1}
<s_1-s_2<
d\left(\frac1{p_1}-\frac1{p_2}\right).
\end{equation}
Then the embedding \eqref{eq:main-embedding}
is compact and \eqref{eq:sparse-window} holds.
\end{corollary}

\begin{proof}
By Lemma~\ref{lem:Wj-star}, the embedding
\eqref{eq:main-embedding} is compact and
\[
\|(W_j^*)_{j\ge J}\|_{\ell_{q_*}}\sim W_J^*.
\]
Since \eqref{eq:improved-directionB-condition}
implies $\kappa_{\varphi_1}<d/p_1$,
the assertion follows from
Theorem~\ref{thm:sparse-window}{\rm(i)}.
\end{proof}

\begin{remark}\label{rem:sharpness-condition}
If $q_1>q_2$, then $q_*<\infty$ and
condition \eqref{eq:tail-condition} is equivalent to
\[
s_1-s_2>
\left(1-\frac{p_1}{p_2}\right)\kappa_{\varphi_1}.
\]
Sufficiency follows by choosing $\sigma>\kappa_{\varphi_1}$
with $s_1-s_2>(1-p_1/p_2)\sigma$ and using
\eqref{eq:geometric-h-star}.
To prove necessity, suppose that
\eqref{eq:tail-condition} holds and put
\[
S_J=\sum_{j\ge J}(W_j^*)^{q_*},
\qquad J\in\mathbb N_0.
\]
Then there exists a constant $C>1$ such that
\[
S_J\le C(W_J^*)^{q_*},
\qquad J\in\mathbb N_0.
\]
Consequently,
\[
S_{J+1}=S_J-(W_J^*)^{q_*}
\le(1-C^{-1})S_J,
\]
and hence
\[
(W_{J+K}^*)^{q_*}
\le S_{J+K}
\le(1-C^{-1})^KS_J
\lesssim(1-C^{-1})^K(W_J^*)^{q_*}.
\]
Thus there exists $\varepsilon>0$, which may be chosen
smaller than $s_1-s_2$, such that
\[
W_{J+K}^*\lesssim2^{-K\varepsilon}W_J^*,
\qquad J,K\in\mathbb N_0.
\]
By \eqref{eq:Wj-star}, this is equivalent to
\[
\frac{\varphi_1(2^{-J})}
{\varphi_1(2^{-(J+K)})}
\lesssim
2^{K\frac{s_1-s_2-\varepsilon}{1-p_1/p_2}},
\qquad J,K\in\mathbb N_0.
\]
Therefore, by \eqref{eq:upper-growth},
\[
\kappa_{\varphi_1}
\le\frac{s_1-s_2-\varepsilon}{1-p_1/p_2}
<\frac{s_1-s_2}{1-p_1/p_2},
\]
as desired.

If $q_1\le q_2$, then $q_*=\infty$ and
condition \eqref{eq:tail-condition} is equivalent to
\[
\frac{\varphi_1(2^{-J})}
{\varphi_1(2^{-(J+K)})}
\lesssim
2^{K\frac{s_1-s_2}{1-p_1/p_2}},
\qquad J,K\in\mathbb N_0.
\]
Thus, in the case $q_1\le q_2$, condition
\eqref{eq:tail-condition} holds if and only if either
$s_1-s_2>(1-p_1/p_2)\kappa_{\varphi_1}$, or
$s_1-s_2=(1-p_1/p_2)\kappa_{\varphi_1}$ and the estimate
in \eqref{eq:upper-growth} holds with
$\sigma=\kappa_{\varphi_1}$.
In the latter case compactness must still be checked separately,
i.e., under \eqref{eq:dominate}, one must have $W_j^*\to 0$.

Consequently, if $q_1>q_2$, then, under the assumptions
$\kappa_{\varphi_1}<d/p_1$ and
$0<s_1-s_2<d(1/p_1-1/p_2)$, the embedding
\eqref{eq:main-embedding} is compact and
\eqref{eq:sparse-window} holds if and only if
\eqref{eq:dominate} and
\eqref{eq:improved-directionB-condition} hold.
\end{remark}

We illustrate the above results by considering the Morrey
function in \eqref{eq:phi-log-example}.

\begin{corollary}\label{cor:log-exception}
Let $0<p_1<p_2\le u<\infty$, $s_i\in\mathbb R$,
$0<q_i\le\infty$, $i=1,2$, and $0\le b\le d/u$.
Let $\varphi$ be given by \eqref{eq:phi-log-example}.
Assume
\[
\frac d u\left(1-\frac{p_1}{p_2}\right)
<s_1-s_2<
d\left(\frac1{p_1}-\frac1{p_2}\right)
\]
and put
\begin{equation}\label{eq:alpha-log}
\alpha=
\frac{u}{u-p_1}\left(\frac{s_1-s_2}{d}-\frac{p_1}{u}\left(\frac{1}{p_1}-\frac{1}{p_2}\right)\right).
\end{equation}
Then the embedding \eqref{eq:main-embedding} with
$\varphi_1=\varphi_2=\varphi$ is compact and
\begin{equation}\label{eq:log-window}
e_k(\operatorname{id}_{\mathcal N})\sim
k^{-\alpha}
(\log(e+k))^{bp_1(\alpha-1/p_1+1/p_2)+\alpha},
\qquad k\in\mathbb N.
\end{equation}
\end{corollary}

\begin{proof}
By Example~\ref{ex:admissible}(ii) with $p=u$,
we have
$\varphi\in\mathcal G_u\subset\mathcal G_{p_2}$.
Since $0<\varphi(t)\le1$ for $0<t\le1$,
condition \eqref{eq:dominate} is satisfied.
Since $\kappa_\varphi\le d/u$,
Corollary~\ref{cor:sharp-window} applies.
Furthermore,
\begin{align*}
V_J&\sim
2^{Jd(1-p_1/u)}(1+J)^{bp_1+1},\\
W_J^*&\sim
2^{-J(s_1-s_2-(d/u)(1-p_1/p_2))}
(1+J)^{-b(1-p_1/p_2)}.
\end{align*}
By \eqref{eq:alpha-log}, we obtain
\[
W_J^*\sim
V_J^{-\alpha}
(1+J)^{bp_1(\alpha-1/p_1+1/p_2)+\alpha}.
\]
Since $1+J\sim\log(e+V_J)$ and consecutive values
of $V_J$ are comparable, \eqref{eq:sparse-window}
and monotonicity yield \eqref{eq:log-window}.
\end{proof}

\begin{remark}\label{rem:HS20-comp}
For $\varphi_i(t)=t^{d/u_i}$, $t>0$, $0<p_i\le u_i<\infty$,
$i=1,2$, with $p_1<p_2$ and $1/u_2\ge p_1/(u_1p_2)$,
condition \eqref{eq:dominate} holds. Assume that
\[
\frac{dp_1}{u_1}\left(\frac1{p_1}-\frac1{p_2}\right)
<s_1-s_2<d\left(\frac1{p_1}-\frac1{p_2}\right).
\]
Then $u_1>p_1$ and $\kappa_{\varphi_1}=d/u_1$.
By Corollary~\ref{cor:sharp-window}, the embedding is compact and
\[
e_{\lceil V_J\rceil}(\operatorname{id}_{\mathcal N})
\sim 2^{-J(s_1-s_2-(d/u_1)(1-p_1/p_2))},
\qquad V_J\sim 2^{Jd(1-p_1/u_1)}(1+J).
\]
As in the proof of Corollary~\ref{cor:log-exception}, we obtain
\[
e_k(\operatorname{id}_{\mathcal N})\sim
k^{-\alpha}(\log(e+k))^\alpha,\qquad k\in\mathbb N,
\]
where $\alpha=((s_1-s_2)/d-(p_1/u_1)(1/p_1-1/p_2))/(1-p_1/u_1)$.
For $1/u_2>p_1/(u_1p_2)$, this improves the bounds in
\cite[Theorem~4.4(ii)]{HS20} for Besov--Morrey spaces on bounded
smooth domains by identifying the precise logarithmic factor
in the above strict parameter range. The case $u_1=u_2=u$ is
also contained in Corollary~\ref{cor:log-exception} with $b=0$.
\end{remark}

We next consider the limiting case
$s_1-s_2=(d/u)(1-p_1/p_2)$ for the Morrey function in
\eqref{eq:phi-log-example}.

\begin{corollary}\label{cor:lower-endpoint}
Let $0<p_1<p_2\le u<\infty$, $s_i\in\mathbb R$,
$0<q_i\le\infty$, $i=1,2$, and $0\le b\le d/u$.
Let $\varphi$ be given by \eqref{eq:phi-log-example}
and assume
\[
s_1-s_2=
\frac d u\left(1-\frac{p_1}{p_2}\right).
\]
Then the embedding \eqref{eq:main-embedding}
with $\varphi_1=\varphi_2=\varphi$ is compact
if and only if
\begin{equation}\label{eq:lower-endpoint-condition}
b\left(1-\frac{p_1}{p_2}\right)>\frac1{q_*},
\end{equation}
where $q_*$ is given by \eqref{eq:qstar}.
In this case,
\begin{equation}\label{eq:lower-endpoint-entropy}
e_k(\operatorname{id}_{\mathcal N})
\sim
(\log(e+k))^{-b(1-p_1/p_2)+1/q_*},
\qquad k\in\mathbb N.
\end{equation}
\end{corollary}

\begin{proof}
Since $\varphi\in\mathcal G_u$ and $u>p_1$,
we have $\kappa_\varphi\le d/u<d/p_1$.
Moreover, \eqref{eq:dominate} holds and
\[
W_j\sim W_j^*
\sim(1+j)^{-b(1-p_1/p_2)}.
\]
By \cite[Theorem~4.1]{HMS26}, the embedding
\eqref{eq:main-embedding} is compact if and only if
$(W_j)_j\in\ell_{q_*}$ when $q_1>q_2$, or
$W_j\to 0$ as $j\to \infty$ when $q_1\le q_2$.
In either case, this is equivalent to
\eqref{eq:lower-endpoint-condition}.

In this case, Theorem~\ref{thm:sparse-window}{\rm(i)} yields
\[
e_{\lceil V_J\rceil}(\operatorname{id}_{\mathcal N})
\sim\|(W_j^*)_{j\ge J}\|_{\ell_{q_*}}
\sim(1+J)^{-b(1-p_1/p_2)+1/q_*}.
\]
On the other hand,
\[
V_J\sim
2^{Jd(1-p_1/u)}(1+J)^{bp_1+1}.
\]
Consequently, $1+J\sim\log(e+V_J)$.
Since consecutive values of $V_J$ are comparable,
the monotonicity of entropy numbers yields
\eqref{eq:lower-endpoint-entropy}.
\end{proof}

%======================================================
\section{Further results and an application}\label{sec:applications}
%======================================================

We transfer some of the results for generalized Besov--Morrey
spaces to the related smoothness scales and apply them to the
solution operator of the Dirichlet problem.

%======================================================
\subsection{Entropy numbers of embeddings between related spaces}\label{ssec:entropy-E}
%======================================================

Let $s\in\mathbb R$, $0<p<\infty$, $0<q\le\infty$ and
$\varphi\in\mathcal G_p$. We recall the embeddings
\begin{equation}\label{eq:N-E-N}
\mathcal N^s_{\varphi,p,\min(p,q)}(\Omega)
\hookrightarrow\mathcal E^s_{\varphi,p,q}(\Omega)
\hookrightarrow\mathcal N^s_{\varphi,p,\infty}(\Omega),
\end{equation}
assuming \eqref{eq:int-con} when $q<\infty$; cf.\
\cite[Theorem~4.3]{HLMS25} and \cite[(2.13)]{HMS26}.
By \cite[(2.9), (2.10)]{HMS26}, we also have
\begin{equation}\label{eq:N-B-N}
\mathcal N^s_{\varphi,p,q}(\Omega)
\hookrightarrow B^{s,\varphi}_{p,q}(\Omega)
\hookrightarrow B^{s,\varphi}_{p,\infty}(\Omega)
=\mathcal N^s_{\varphi,p,\infty}(\Omega)
\end{equation}
and, with \eqref{eq:int-con} when $q<\infty$,
\begin{equation}\label{eq:F-E}
F^{s,\varphi}_{p,q}(\Omega)=\mathcal E^s_{\varphi,p,q}(\Omega)
\end{equation}
with equivalent quasi-norms. These relations hold on $\mathbb R^d$
and pass to the restriction spaces on $\Omega$.

\begin{proposition}\label{prop:E-comparison}
Let $s_i\in\mathbb R$, $0<p_i<\infty$, $0<q_i\le\infty$ and
$\varphi_i\in\mathcal G_{p_i}$, $i=1,2$. For the
$\mathcal E$- and $F$-spaces assume additionally that $\varphi_i$
satisfies \eqref{eq:int-con} whenever $q_i<\infty$.
Let $\mathcal X_i(\Omega)$ denote one of the spaces
\[
\mathcal E^{s_i}_{\varphi_i,p_i,q_i}(\Omega),\qquad
B^{s_i,\varphi_i}_{p_i,q_i}(\Omega),\qquad
F^{s_i,\varphi_i}_{p_i,q_i}(\Omega),\qquad i=1,2,
\]
and set $\theta_i=q_i$ for the $B$-spaces and
$\theta_i=\min(p_i,q_i)$ for the $\mathcal E$- and $F$-spaces.
Assume that the embedding
\[
\operatorname{id}_{\mathcal N,-}:
\mathcal N^{s_1}_{\varphi_1,p_1,\infty}(\Omega)
\hookrightarrow \mathcal N^{s_2}_{\varphi_2,p_2,\theta_2}(\Omega)
\]
is compact. Then the embeddings
\[
\operatorname{id}_{\mathcal X}:\mathcal X_1(\Omega)
\hookrightarrow \mathcal X_2(\Omega),\qquad
\operatorname{id}_{\mathcal N,+}:
\mathcal N^{s_1}_{\varphi_1,p_1,\theta_1}(\Omega)
\hookrightarrow \mathcal N^{s_2}_{\varphi_2,p_2,\infty}(\Omega)
\]
are compact and
\begin{equation}\label{eq:E-entropy-comparison}
e_k(\operatorname{id}_{\mathcal N,+})\lesssim
e_k(\operatorname{id}_{\mathcal X})\lesssim
e_k(\operatorname{id}_{\mathcal N,-}),\qquad k\in\mathbb N.
\end{equation}
\end{proposition}

\begin{proof}
In view of \eqref{eq:N-E-N}--\eqref{eq:F-E}, we have
$\mathcal N^{s_i}_{\varphi_i,p_i,\theta_i}(\Omega)
\hookrightarrow\mathcal X_i(\Omega)
\hookrightarrow\mathcal N^{s_i}_{\varphi_i,p_i,\infty}(\Omega)$.
Consequently, $\operatorname{id}_{\mathcal X}$ factors through
$\operatorname{id}_{\mathcal N,-}$, while
$\operatorname{id}_{\mathcal N,+}$ factors through
$\operatorname{id}_{\mathcal X}$. Compactness and the asserted
inequalities for entropy numbers follow from these factorizations and
\eqref{eq:entropy-ideal}.
\end{proof}

The equivalences for the entropy numbers in Corollaries~\ref{cor:range}
and~\ref{cor:sharp-window} and Theorem~\ref{thm:large-smoothness}
are independent of the fine indices. Together with the bounds in Theorems~\ref{thm:global}
and~\ref{thm:endpoint}, they yield the following consequences
for the three related scales.

\begin{corollary}\label{cor:E-entropy}
Let the spaces $\mathcal X_i(\Omega)$ be as in
Proposition~\ref{prop:E-comparison}, with the corresponding
admissibility assumptions.
\begin{enumerate}[label=\textnormal{(\roman*)}]
\item If $W_j\lesssim2^{-j(s_1-s_2-\gamma)}$, $j\in\mathbb N_0$, for some
$0\le\gamma<s_1-s_2$, then $\operatorname{id}_{\mathcal X}$ is compact and
\[
k^{-(s_1-s_2)/d}\lesssim e_k(\operatorname{id}_{\mathcal X})
\lesssim k^{-(s_1-s_2-\gamma)/d},\qquad k\in\mathbb N.
\]
In particular, if $s_1>s_2$ and
$W_j\lesssim 2^{-j(s_1-s_2)}$, $j\in\mathbb N_0$,
then $e_k(\operatorname{id}_{\mathcal X})\sim k^{-(s_1-s_2)/d}$.
\item If $p_1<p_2$, \eqref{eq:dominate} holds and
\[
s_1-s_2>d\left(\frac1{p_1}-\frac1{p_2}\right),
\]
then $\operatorname{id}_{\mathcal X}$ is compact and
$e_k(\operatorname{id}_{\mathcal X})\sim k^{-(s_1-s_2)/d}$,
$k\in\mathbb N$.
\item If $p_1<p_2$ and \eqref{eq:dominate} and
\eqref{eq:improved-directionB-condition} hold, then
$\operatorname{id}_{\mathcal X}$ is compact and the estimates
\eqref{eq:sparse-window} hold with $\operatorname{id}_{\mathcal X}$
in place of $\operatorname{id}_{\mathcal N}$.
In particular, under the assumptions of Corollary~\ref{cor:log-exception},
the estimates \eqref{eq:log-window} hold for $\operatorname{id}_{\mathcal X}$.
\item If $p_1<p_2$, \eqref{eq:dominate} holds,
$\kappa_{\varphi_1}<d/p_1$ and
$s_1-s_2=d(1/p_1-1/p_2)$, then $\operatorname{id}_{\mathcal X}$
is compact and \eqref{eq:endpoint} holds with
$\operatorname{id}_{\mathcal X}$ in place of $\operatorname{id}_{\mathcal N}$
and $\theta_2$ in place of $q_2$ in the logarithmic exponent,
where $\theta_2$ is defined in Proposition~\ref{prop:E-comparison}.
\end{enumerate}
Here $W_j$ is defined by \eqref{eq:Wj}.
\end{corollary}

\begin{proof}
Apply the corresponding result in Sections~\ref{sec:general} and~\ref{sec:sparse}
to the two Besov--Morrey embeddings in Proposition~\ref{prop:E-comparison}.
The conclusions follow from \eqref{eq:E-entropy-comparison}. In part {\rm(iv)},
the fine index of the target in the upper comparison embedding is $\theta_2$.
\end{proof}

\begin{remark}
The above result provides sufficient conditions for the stated
estimates. It does not characterize the entropy numbers of all
compact embeddings within the three related scales. For further
compactness criteria we refer to \cite[Section~5]{HMS26}.
\end{remark}

%======================================================
\subsection{Application to the Dirichlet problem}\label{ssec:dirichlet}
%======================================================

As an application of our embedding results, we investigate the
entropy numbers of the solution operator for the Dirichlet problem
with data in generalized Besov--Morrey spaces.

Consider the Dirichlet problem
\begin{equation}\label{eq:poisson-map}
\begin{cases}
-\Delta u=f &\text{in }\Omega,\\
u|_{\partial\Omega}=0.&
\end{cases}
\end{equation}
Since $\Omega$ is a bounded $C^\infty$ domain, the solution
operator $S_D:L_2(\Omega)\to Z$, where
\[
Z=H^2(\Omega)\cap H_0^1(\Omega),\qquad
\|u\|_Z=\|u\|_{H^2(\Omega)},
\]
is an isomorphism by the existence theorem and boundary elliptic
regularity; see \cite[Chapter~6]{Evans10}. Its inverse is
$u\mapsto-\Delta u$. If $X$ is a (quasi-)Banach space continuously
embedded into $L_2(\Omega)$ and $\operatorname{id}_X:X\hookrightarrow L_2(\Omega)$
denotes the embedding, the solution operator restricted to $X$
is $S_X=S_D\circ\operatorname{id}_X$. The ideal property
\eqref{eq:entropy-ideal} applied to $S_X$ and to the identity
$\operatorname{id}_X=S_D^{-1}\circ S_X$ yields
\begin{equation}\label{eq:poisson-ideal}
\|S_D^{-1}\|^{-1}e_k(\operatorname{id}_X)
\le e_k(S_X)\le\|S_D\|e_k(\operatorname{id}_X),\qquad k\in\mathbb N.
\end{equation}
In particular, if $\operatorname{id}_X$ is compact, then $S_X$
is compact and its entropy numbers are equivalent to those of
$\operatorname{id}_X$.

\begin{corollary}\label{cor:exceptional-poisson}
Let $0<p<2$, $0<q\le\infty$, $s\in\mathbb R$
and $\varphi\in\mathcal G_p$.
Put
\[
X=\mathcal N^s_{\varphi,p,q}(\Omega),
\qquad
Z=H^2(\Omega)\cap H_0^1(\Omega).
\]
Let $S_X:X\to Z$ denote the solution operator
associated with the Dirichlet problem
\eqref{eq:poisson-map} whenever
$X\hookrightarrow L_2(\Omega)$.

\begin{enumerate}[label=\textnormal{(\roman*)}]
\item If
\[
s>d\left(\frac1p-\frac12\right),
\]
then $X\hookrightarrow L_2(\Omega)$ and $S_X:X\to  Z$ are compact,
and
\[
e_k(S_X)\sim k^{-s/d},
\qquad k\in\mathbb N.
\]

\item Assume, in addition, that
$\varphi\in\mathcal G_v$ for some $p<v<\infty$
and
\begin{equation}\label{eq:poisson-conditions}
\frac d v\left(1-\frac p2\right)
<s<d\left(\frac1p-\frac12\right).
\end{equation}
Then $X\hookrightarrow L_2(\Omega)$ and $S_X:X\to  Z$ are compact.
For $J\in\mathbb N_0$, put
\[
V_J=2^{Jd}\varphi(2^{-J})^p
\left(1+\log\frac1{\varphi(2^{-J})}\right).
\]
For every sufficiently large $J$,
\begin{equation}\label{eq:exceptional-poisson}
e_{\lceil V_J\rceil}(S_X)\sim
2^{-Js}\varphi(2^{-J})^{p/2-1},
\end{equation}
with constants independent of $J$.

\item Under the assumptions of {\rm(ii)}, let
$\varphi$ be given by \eqref{eq:phi-log-example}
with $u=v$ and $0\le b\le d/v$. Put
\[
\alpha=\frac{v}{v-p}\left(\frac{s}{d}-\frac{p}{v}\left(\frac{1}{p}-\frac{1}{2}\right)\right).
\]
Then
\begin{equation}\label{eq:poisson-log}
e_k(S_X)\sim k^{-\alpha}
(\log(e+k))^{bp(\alpha-1/p+1/2)+\alpha},\qquad k\in\mathbb N.
\end{equation}

\item If $\kappa_{\varphi}<d/p$ and $s=d(1/p-1/2)$, then
$X\hookrightarrow L_2(\Omega)$ and $S_X:X\to  Z$ are compact and
\[
 k^{-(1/p-1/2)}\lesssim e_k(S_X)\lesssim
 k^{-(1/p-1/2)}(\log(e+k))^{2(1/p-1/2)+1/2},
 \qquad k\in\mathbb N.
\]
\end{enumerate}
\end{corollary}

\begin{proof}
In the embedding \eqref{eq:main-embedding}, take
\[
p_1=p,\quad p_2=q_2=2,\quad q_1=q,
\quad s_1=s,\quad s_2=0,
\]
and $\varphi_1=\varphi$,
$\varphi_2(t)=t^{d/2}$, $t>0$.
Recall that
\[
\mathcal N^0_{\varphi_2,2,2}(\Omega)
=B^0_{2,2}(\Omega)=L_2(\Omega)
\]
with equivalent norms.

By \eqref{eq:Gp} and $\varphi(1)=1$,
\[
\varphi(t)^{p/2}\ge t^{d/2},
\qquad 0<t\le1.
\]
Hence condition \eqref{eq:dominate} is satisfied.

Part {\rm(i)} follows from
Theorem~\ref{thm:large-smoothness}
and \eqref{eq:poisson-ideal}.

Under the assumptions of {\rm(ii)},
we have $\kappa_\varphi\le d/u$.
Consequently, Corollary~\ref{cor:sharp-window}
applies, which, together with
\eqref{eq:poisson-ideal},
yields \eqref{eq:exceptional-poisson}.

To prove {\rm(iii)}, we argue as in the proof of
Corollary~\ref{cor:log-exception}.
Since
\[
V_J\sim 2^{Jd(1-p/u)}(1+J)^{ap+1},
\]
we obtain
\[
2^{-Js}\varphi(2^{-J})^{p/2-1}
\sim
V_J^{-\alpha}
(1+J)^{ap(\alpha-1/p+1/2)+\alpha}.
\]
Since $1+J\sim\log(e+V_J)$ and consecutive
values of $V_J$ are comparable,
\eqref{eq:exceptional-poisson} and the
monotonicity of entropy numbers yield
\eqref{eq:poisson-log}.

Finally, part {\rm(iv)} follows from
Theorem~\ref{thm:endpoint} with $q_2=2$
and \eqref{eq:poisson-ideal}.
\end{proof}

\begin{remark}
If $2\le p<\infty$, $s>0$ and $\varphi\in\mathcal G_p$, the
corresponding solution operator $S_X$ also satisfies
$e_k(S_X)\sim k^{-s/d}$. Indeed, by \eqref{eq:Gp},
$\varphi(t)\ge t^{d/p}\ge t^{d/2}$ for $0<t\le1$, so
Corollary~\ref{cor:range} applies to the compact embedding into
$L_2(\Omega)$. The assertion follows from \eqref{eq:poisson-ideal}.

Let $0<p<2$, $0<q\le\infty$, $\varphi\in\mathcal G_p$,
$0<s<d(1/p-1/2)$ and $\kappa_\varphi<d/p$. If
$X=\mathcal N^s_{\varphi,p,q}(\Omega)$ is compactly embedded
in $L_2(\Omega)$, then Theorem~\ref{thm:sparse-window}{\rm(i)}
and \eqref{eq:poisson-ideal} give
\[
e_{\lceil V_J\rceil}(S_X)\sim
\left\|\left(2^{-js}\varphi(2^{-j})^{p/2-1}\right)_{j\ge J}
\right\|_{\ell_{q_*}},\qquad
\frac1{q_*}=\left(\frac12-\frac1q\right)_+,
\]
for sufficiently large $J$, with $V_J$ as in part {\rm(ii)} of
Corollary~\ref{cor:exceptional-poisson}.
For example, let $0<p<2$, $0<q\le\infty$, $p<u<\infty$,
and let $\varphi$ be given by \eqref{eq:phi-log-example} with
$0\le a\le d/u$ and $s=(d/u)(1-p/2)$. Since
$W_j\sim(1+j)^{-a(1-p/2)}$, the compactness criterion in
\cite[Theorem~4.1]{HMS26} shows that $X$ is compactly embedded
in $L_2(\Omega)$ if and only if $a(1-p/2)>1/q_*$.
In this case, the same calculation as in the proof
of Corollary~\ref{cor:lower-endpoint} yields
\[
e_k(S_X)\sim (\log(e+k))^{-a(1-p/2)+1/q_*},\qquad k\in\mathbb N.
\]

The above estimates describe the size of the solution set
$S_X(B_X)$ in the $H^2(\Omega)$-norm. They follow from our embedding results and classical elliptic
regularity.
\end{remark}

\section*{Acknowledgements}

The author thanks Professor Leszek Skrzypczak  
for valuable discussions on a separate joint research project,
which inspired the introduction of the growth index
$\kappa_\varphi$ in Section~\ref{sec:sparse}.

\section*{Declarations}

\noindent\textbf{Conflict of interests.}
The author declares no conflict of interests.

\medskip
\noindent\textbf{Data availability.}
No datasets were generated or analyzed during
the present paper.

%\medskip
%\noindent\textbf{Funding.}
%No funding was received for this paper.

\medskip
\noindent\textbf{Use of generative AI.}
The mathematical development of this paper was guided
by the author's own ideas and investigations.
AI tools were used as a supplementary tool in examining technical details
and improving the presentation of the manuscript.
All mathematical results and proofs in the final
manuscript were independently verified and finalized
by the author, who takes full responsibility for
the content of the paper.

\bigskip~

{\small
\noindent
Zhen Liu\\
Laboratory of Mathematics and Complex Systems (Ministry of Education of China)\\
School of Mathematical Sciences \\
Beijing Normal University\\
100875 Beijing\\
People's Republic of China\\
{\tt zhen.liu@bnu.edu.cn}
}

\end{document}